\documentclass[reqno]{amsart}

\usepackage{lipsum} 
\usepackage{etoolbox}
\patchcmd{\subsection}{\bfseries}{\itshape}{}{}
\patchcmd{\subsection}{-.5em}{.5em}{}{}

\usepackage{enumitem}
\usepackage{amsmath}
\usepackage[lite]{amsrefs}

\usepackage{amssymb}

\usepackage[all,cmtip]{xy}

\allowdisplaybreaks[4]

\newcommand{\R}{\mathbb{R}}

\newcommand{\E}{\mathcal{E}}

\renewcommand{\epsilon}{\varepsilon}

\numberwithin{equation}{section} 

\newtheorem{thm}{Theorem}[section]

\newtheorem{lem}[thm]{Lemma}
\newtheorem{prop}[thm]{Proposition}

\theoremstyle{definition}

\begin{document}
\title{Construction of strongly interacting two-bubble blow-up solutions for the mass-critical fractional Schr\"odinger equations}\def\rightmark{FRACTIONAL NLS}

\author{Yuanyuan ZHAO}

\date{}

\begin{abstract}
We consider the mass-critical fractional nonlinear Schr\"odinger equation
$$iu_t-D^\alpha u+|u|^{2\alpha}u=0,\quad x\in\R, \quad 1<\alpha<2.$$
We prove the existence of finite time blow-up solutions that asymptotically decompose into the sum of two solitary waves centered at two symmetric points. Moreover, these solutions exhibit the blow-up rate
$$\|D^{\frac{\alpha}{2}}u\|_{L^2}\sim |t|^{-\frac{\alpha}{\alpha-1}},\quad \text{as}\quad t\to 0^-.$$
\end{abstract}

\maketitle

\section{Introduction}
\subsection{Setting of the problem}
We consider the following mass critical fractional NLS:
\begin{equation}\label{eq1.1}
\begin{cases}
iu_t-D^\alpha u+|u|^{2\alpha}u=0,\quad 1<\alpha<2\\
u(0,x)=u_0(x)\in H^{\alpha/2}(\R),
\end{cases}
\end{equation}
where $\mathcal{F}(D^\alpha u)=|\xi|^{\alpha}\mathcal{F}(u)$.

Equation \eqref{eq1.1} appears as a canonical model for an $L^2$-critical evolution equation in which the dispersive operator is given by a fractional power of the Laplacian. Nonlocal dispersive equations of this type occur in a number of physical and applied contexts, see, for instance, \cite{application1,application2,application3,application4,application5,application6,application7,application8,application9} and the references therein.

Let us first recall some basic facts concering \eqref{eq1.1}. Since $1<\alpha<2$, the Sobolev embedding $H^{\alpha/2}(\R)\hookrightarrow L^\infty(\R)$ implies that the nonlinearity $u\mapsto |u|^{2\alpha}u$ is locally Lipschitz on $H^{\alpha/2}(\R)$. Consequently, the locally well-posedness of the Cauchy problem for equation \eqref{eq1.1} in the energy space $H^{\alpha/2}(\R)$ follows from a standard fixed-point argument. In particular, the following blow-up alternative holds: if $u\in C^0([0,T),H^{\frac{\alpha}{2}})$ is a solution to \eqref{eq1.1} with maximal lifetime $0<T\leq\infty$, then
$$T<\infty \text{ implies } \lim_{t\to T}\|u(t)\|_{H^{\frac{\alpha}{2}}}=+\infty.$$

Moreover, \eqref{eq1.1} possesses an infinite-dimensional Hamiltonian structure and is endowed with the following three conserved quantities:
\begin{itemize}
\item Mass: $M(u(t))=\int_\R |u(t)|^2\,dx= M(u(0))$;
\item Energy: $E(u(t))=\frac{1}{2}\int_\R |D^{\frac{\alpha}{2}} u(t)|^2\,dx-\frac{1}{2(\alpha+1)}\int_\R|u(t)|^{2\alpha+2}\,dx=E(u(0))$;
\item Momentum: $P(u(t))=\Im(\int_\R \nabla u(t)\bar u(t)\,dx)=P(u(0))$.
\end{itemize}

A classical variational argument yields a positive even ground state solution $Q\in  H^{\frac{\alpha}{2}}(\R)$ to
$$D^\alpha Q+Q-Q^{2\alpha+1}=0$$
which attains equality in the sharp Gagliardo–Nirenberg inequality
$$\|u\|_{L^{2\alpha+2}}^{2\alpha+2}\leq C \left(\int_\R |D^{\frac{\alpha}{2}}u|^2\,dx\right)\left(\int_\R |u|^2\,dx\right)^\alpha.$$
By the uniqueness theorem of Frank and Lenzmann \cite{Q1}, $Q$ is the unique positive ground state of the above equation up to translation.

The ground state and the corresponding sharp Gagliardo--Nirenberg inequality provide a fundamental threshold for the dynamics of \eqref{eq1.1}. In particular, solutions with mass strictly below that of the ground state $\|u\|_{L^2}<\|Q\|_{L^2}$ exist globally in time and remain bounded in $H^{\frac{\alpha}{2}}$. Thus, finite-time blow-up can only occur at or above the ground-state mass.

\subsection{Blow-up dynamics for the mass-critical problems}
We briefly review some blow-up dynamics for some mass-critical problems in this subsection.

For $\alpha=2$, the equation reduces to the classical mass-critical NLS. Weinstein's sharp interpolation inequality gives global existence in $H^1$ below ground state mass \cite{weinstein1983sharp}. Dodson \cite{dodson2015global} proved that every $L^2(\R)$ solution with math below ground state scatters in both time directions.

At the threshold $M(u)=M(Q)$, the pseudo-conformal transformation of the standing wave $e^{it}Q$ gives an explicit solution with blow up rate $\|\nabla u(t)\|_{L^2}\sim \frac{1}{|T-t|}$. Merle \cite{merle1993} proved that, up to symmetries, this is the only minimal-mass $H^1$ solution that blows up in finite time.

Above the threshold $M(u)>M(Q)$, Ogawa and Tsutsumi \cite{ogawa1991} proved that every $H^1(\mathbb R)$ solution with negative energy blows up in finite time. For mass slightly above $M(Q)$, a well-studied blow-up rate is 
$$\|\nabla u(t)\|_{L^2}\sim \sqrt{\frac{\log|\log (T-t)|}{T-t}}.$$
Perelman \cite{perelman2001} established this log-log blow-up law for an open set of even initial data in $\Sigma=\{f\in H^1(\R):xf\in L^2(\R)\}$. Subsequent works of Merle and Raphaël \cite{merle2004universality,mr2005,mr2006,raphael2005} then established the stability of this blow-up regime in $H^1$. The log-log regime also admits multi-bubble solutions. Fan \cite{fan2017} constructed solutions that blow up at any prescribed finite set of distinct points at a common time $T$, with each bubble obeying the log-log law. In the pseudo-conformal regime, Merle \cite{merle1990construction} had earlier constructed solutions with the same prescribed-point geometry. In two dimensions, Martel and Raphael \cite{martel2018strongly} constructed finite-time blow-up solutions with strongly interacting bubbles whose centers converge to the same point as $t\to T^-$ and the interaction between the bubbles yields the blow-up rate 
$$\|\nabla u(t)\|_{L^2}\sim \frac{|\log(T-t)|}{T-t}.$$

For the half-wave case $\alpha=1$, the equation has no pseudo-conformal symmetry. Krieger, Lenzmann and Raphael \cite{half-wave} constructed minimal-mass blow-up solutions with prescribed positive energy and arbitrary momentum. The blow-up rate of their solutions is given by $\|D^{1/2}u(t)\|_{L^2}\sim (T-t)^{-1}$. Cao, Su and Zhang \cite{csz2024} constructed solutions concentrating at any prescribed set of $K$ distinct points. Slightly above the threshold, Kim, Kwon and Park \cite{kkp2025} constructed unstable blow-up solutions with a regular remainder. For even data of negative energy and mass slightly above $M(Q)$, Park \cite{park2026} proved finite-time blow-up and Kim, Kwon and Park \cite{kkp2026} obtained a log-log upper bound on the blow-up rate.

For $1<\alpha<2$, Krieger, Lenzmann and Raphael \cite{half-wave} remarked after their half-wave theorem that the minimal-mass construction should extend to this range. Dinh \cite{VanDuongDinh} proved that any minimal-mass solution blowing up in finite time converges, after rescaling, translation and phase rotation, to $Q$ in $H^{\alpha/2}$.  Dodson \cite{dodson2024} later extended this uniqueness result to initial data in $L^2(\R)$.

\subsection{Main result}
In this paper, we construct an example of finite time blow-up solution of \eqref{eq1.1} which decomposes asymptotically into the sum of two solitary waves centered at two symmetric points.
\begin{thm}\label{thm1.1}
For $1<\alpha<2$, there exists a finite time blow up solution $u(t)\in C^0([t_0,0),H^{\frac{\alpha}{2}})$ of (\ref{eq1.1}) with
\begin{equation}
\left\|u(t)-\frac{e^{i\gamma(t)}}{\lambda^{\frac{1}{2}}(t)}\left[Q(\frac{x-x(t)}{\lambda(t)})+Q(\frac{x+x(t)}{\lambda(t)})\right]\right\|_{H^{\frac{\alpha}{2}}}\to 0 \text{ as } t\to 0^-
\end{equation}
and 
\begin{equation}
\lambda(t)=|t|^{\frac{2}{\alpha-1}}(\lambda^*+o(1)),\quad x(t)=x^*+o(1), 
\end{equation}
where $\lambda^*$, $x^*$ are some positive constants and $\gamma(t)$ is some phase parameter. Moreover, the blow up speed is given by
\begin{equation}\label{eq1.6}
\|D^{\frac{\alpha}{2}}u\|_{L^2}^2=2(\lambda^*)^{-\alpha}|t|^{-\frac{2\alpha}{\alpha-1}}\|D^{\frac{\alpha}{2}} Q\|_{L^2}^2+O(|t|^{\frac{2}{\alpha-1}})\text{ as } t\to 0^-.
\end{equation}
\end{thm}

\textit{Comments on Theorem \ref{thm1.1}}

\textit{1.Strong interaction and blow-up rate.}
In our construction, although the two bubbles concentrate at distinct points, their interaction strongly affects their dynamics. More precisely, the algebraic tails of the bubbles contribute to the mass of the approximate profile at order $z^{-(\alpha+1)}$, where $2z$ denotes the distance between their centers in rescaled variables. To cancel this contribution, we introduce a profile correction whose coefficient $a=-C_a z^{-(1+\alpha)}$ enters the modulation equation for $b$:
$$b_s+\frac{\alpha}{2}b^2-a=o(b^2).$$
Along the solution we constructed here, we also have $a=\frac{1}{2}b^2+o(b^2)$
and $\frac{\lambda_s}{\lambda}+b=o(b)$. The above modulation equations then implies that the interaction contributes at leading order to the blow-up dynamics.

Strong interactions of this kind, in which the interaction between the bubbles enters the modulation equations at leading order, have been observed in a number of works. See, for example, the work of Martel and Raphael for the mass-critical NLS \cite{martel2018strongly}, Combet and Martel for the critical gKdV equation \cite{combet2018construction}, and Pilod and Valet for the Zakharov–Kuznetsov equation \cite{pilod2024dynamics}.

\textit{2.Finite-time blow-up at zero energy.}
The solution we constructed in Theorem \ref{thm1.1} has zero energy
and mass $2M(Q)$.  For the same equation, Dinh \cite{dinh2018blow} proved that a solution with negative energy either blows up in finite time or has unbounded $\dot H^{\alpha/2}$-norm along a sequence of times tending to infinity. Our construction provides an example of finite-time blow-up at two distinct points outside the scope of Dinh’s negative-energy criterion.
A related zero-energy solution for the classical mass-critical NLS was constructed by Martel and Raphael in \cite{martel2018strongly}. In their construction, the bubbles concentrate at distinct points in infinite time, whereas in Theorem \ref{thm1.1} they do so in finite time. For positive energy, Krieger, Lenzmann and Raphael \cite{half-wave} constructed minimal-mass blow-up solutions with any prescribed positive energy for the half-wave case $\alpha=1$.

\textit{3.More than two bubbles.}
Our construction uses the reflection symmetry that exchanges the two bubbles. Each bubble therefore receives the same leading-order contribution from the interaction, which allows us to describe their scales by a single modulation equation. In the two-dimensional construction of Martel and Raphael \cite{martel2018strongly}, the rotational symmetry of K-sided regular polygon plays this role. On the line, no symmetry group preserving a finite set of three or more distinct points acts transitively on that set. How to construct a solution of \eqref{eq1.1} with three or more strongly interacting bubbles concentrating at distinct points remains open.

\textit{4.The half-wave case.}
At the endpoint $\alpha=1$, we expect an analogous two-bubble solution to exist globally forward in time and to concentrate at two distinct points as $t\to+\infty$. Indeed, with the normalization used in our construction, the formal modulation equations at $\alpha=1$ give $\lambda(s)\sim s^{-1}$ and $z(s)\sim C s$ for some $C>0$. Thus the physical centers $\pm x(s)=\pm\lambda(s)z(s)$ approach $\pm c$, while the change of time variable $dt/ds=\lambda(s)$ gives $t\sim\log s$ and thus $\lambda(t)=e^{-t+o(t)}$.

The difficulty at this case arises in the localized energy estimates. For $1<\alpha<2$, the localization error in the coercivity estimate is $O\bigl(s^{-(2+\frac{\alpha-1}{2(\alpha+1)})}\bigr)$. At $\alpha=1$, this bound becomes $O(s^{-2})$, whereas closing the bootstrap requires a gain over $s^{-2}$ in the estimate for $\|\epsilon\|_{H^{1/2}}^2$. Thus our estimates are insufficient to close the bootstrap, and the construction of such a solution would require a different argument.

\subsection{Notation}
Throughout the paper, the $L^2$ scalar product of two complex valued functions is denoted by
$$\langle f,g\rangle=\Re\left(\int_\R f(x)\bar g(x)\,dx\right).$$
We denote the generator of $L^2$-scaling in one dimension by 
$$\Lambda f=\frac{1}{2}f+xf^\prime.$$

\subsection{Organization of the paper}
The strategy of our proof is inspired by the construction in \cite{martel2018strongly}. We adapt their strategy to the fractional settings, where the nonlocality of the dispersion operator $D^\alpha$ requires several modifications in the construction and modulation analysis.

The rest of the paper is organized as follows. In Section 2, we construct an approximate two-soliton profile and derive precise estimates for the associated error terms. In Section 3, we establish the modulation and coercivity estimates and use a bootstrap argument to obtain uniform control of the modulation parameters and the remainder. Finally, in Section 4, we construct a sequence of backwards solutions and pass to the limit through a standard compactness argument, thereby obtaining the blow-up solution and the asymptotic behavior asserted in Theorem \ref{thm1.1}.

\section{Approximate Profile}
\subsection{Properties of the ground state}

We recall the following result of Eychenne and Valet \cite{eychenne2023decay} on the asymptotic behavior of the ground state $Q$ and its derivatives.
\begin{prop}[Algebraic decay of the ground state]
Define a positive constants
\begin{equation*}
    a_\alpha= \frac{\Gamma(\alpha+1)\sin(\pi\alpha/2)}{\pi}\int_{\mathbb R} Q^{2\alpha+1}(y)\,dy.
\end{equation*}
Then there exist $\beta_0>2\alpha+1$ and $\beta_1>\alpha+2$ such that,
as $|x|\to\infty$,
\begin{equation}\label{eq1.2}
\begin{aligned}
Q(x)=\dfrac{a_\alpha}{|x|^{\alpha+1}}+o(|x|^{-\beta_0}),\quad \text{as }|x|\to \infty,\\
Q'(x)=\dfrac{-a_\alpha(\alpha+1)}{x|x|^{\alpha+1}}+o(|x|^{-\beta_1}),\quad \text{as }|x|\to \infty,
\end{aligned}
\end{equation}
\end{prop}
The above precise algebraic decay is particularly relevant for the construction of multi-soliton configurations, since the interaction between two solitary waves is no longer exponentially small.

We denote the self-adjoint operators generated by linearization at the ground state $Q$ by
$$L_+=D^\alpha+1-(2\alpha+1)Q^{2\alpha},\quad L_-=D^\alpha+1-Q^{2\alpha}.$$
We recall without proof the following standard result about $L_+$ and $L_-$ (see e.g., \cite{Q1}, \cite{frohlich2007boson} and \cite{half-wave}).

\begin{prop}[Properties of the linearized operators]
The following properties hold.
\begin{enumerate}
    \item[(i)] Spectral properties. Both operators are self-adjoint on $L^2(\mathbb R)$ with domain $H^\alpha(\mathbb R)$ and
    $$\sigma_{\mathrm{ess}}(L_+)= \sigma_{\mathrm{ess}}(L_-)= [1,\infty).$$
    The operator $L_-$ is nonnegative. The operator $L_+$ has exactly
    one negative eigenvalue, which is simple and has a strictly positive
    even eigenfunction. Moreover, the null spaces are given by
    $$\ker L_+ = \operatorname{span}\{Q'\},\qquad\ker L_- = \operatorname{span}\{Q\}.$$

    \item[(ii)] Invertibility and decay. The operators $L_+$ and $L_-$ have bounded inverses on $\{Q'\}^{\perp}$ and $\{Q\}^{\perp}$ respectively. Moreover, for any $f\perp Q$ and $g\perp Q'$, we have
    \begin{equation*}
    \bigl\|\langle x\rangle^{\alpha+1}L_-^{-1}f\bigr\|_{L^\infty}
    \lesssim \bigl\|\langle x\rangle^{\alpha+1}f\bigr\|_{L^\infty},\quad
    \bigl\|\langle x\rangle^{\alpha+1}L_+^{-1}g\bigr\|_{L^\infty}
    \lesssim \bigl\|\langle x\rangle^{\alpha+1}g\bigr\|_{L^\infty}.
    \end{equation*}

    \item[(iii)] Scaling identities.
    $$L_+\Lambda Q=-\alpha Q$$

    \item[(iv)] Coercivity.
    Define
    $$
        R_{1,0}=L_-^{-1}(\Lambda Q),
        \qquad
        R_{0,1}=L_-^{-1}(-Q'),
        \qquad
        \rho=L_+^{-1}(-R_{1,0}).
    $$
    There exists $\mu_0>0$ such that
    \begin{equation}\label{eq1.3}
    \begin{aligned}
        &\langle L_+\varepsilon_1,\varepsilon_1\rangle
         +\langle L_-\varepsilon_2,\varepsilon_2\rangle \\
        \geq&
         \mu_0\|\varepsilon\|_{H^{\alpha/2}}^2
         -\frac{1}{\mu_0}\Bigl(
             \langle\varepsilon_1,Q\rangle^2
            +\langle\varepsilon_1,R_{1,0}\rangle^2
            +\langle\varepsilon_1,R_{0,1}\rangle^2
            +\langle\varepsilon_2,\rho\rangle^2
         \Bigr).
    \end{aligned}
    \end{equation}
     for all $\varepsilon=\varepsilon_1+i\varepsilon_2\in H^{\alpha/2}(\mathbb R)$.
\end{enumerate}
\end{prop}

\subsection{Construction of the approximate profile}
We start by constructing an approximate profile. Let $\vec{p}=(\lambda,z,b,\beta,\gamma)$ be a time-dependent parameter vector satisfying $|b|+|\beta|\ll 1$ and $z\gg 1$. Renormalize the flow
$$u(t,x)=\dfrac{e^{i\gamma(s)}}{\lambda^{\frac{1}{2}}(s)}v(s,y),\quad y=\dfrac{x}{\lambda},\quad \dfrac{ds}{dt}=\dfrac{1}{\lambda^\alpha(s)},$$
so that
\begin{equation}\label{eq2.1}
i u_t-D^\alpha u+|u|^{2\alpha}u=\dfrac{e^{i\gamma(s)}}{\lambda^{\frac{1}{2}+\alpha}(s)}\left[i v_s-D^\alpha v-v-|v|^{2\alpha}v-i\left(\frac{\lambda_s}{\lambda}\right)\Lambda v-(\gamma_s-1)v\right].
\end{equation}
For $k=1,2$, define
\begin{equation}
P_k(y,\vec{p})=\left[Q+ibR_{1,0}+i\beta_k R_{0,1}+b^2R_{2,0}+b\beta_k R_{1,1}+\beta_k^2 R_{0,2}+a\rho+z^{-(\alpha+1)}\varphi \right](y-z_k),
\end{equation}
where
\begin{equation*}
\begin{aligned}
\beta=\beta_1=-\beta_2,\quad z=z_1=-z_2,\quad a=-C_a z^{-(\alpha+1)},\quad C_a=\dfrac{a_\alpha \int_\R Q(y)\,dy}{2^{\alpha+2}\langle L_- R_{1,0},R_{1,0}\rangle},
\end{aligned}
\end{equation*}
and
\begin{equation*}
\begin{aligned}
&L_+R_{2,0}=\alpha Q^{2\alpha-1}R_{1,0}^2-\Lambda R_{1,0}+\frac{\alpha}{2}R_{1,0},\\
&L_+R_{1,1}=\nabla R_{1,0}+2\alpha Q^{2\alpha-1}R_{1,0}R_{0,1}-\Lambda R_{0,1}+R_{0,1},\\
&L_+R_{0,2}=\nabla R_{0,1}+\alpha Q^{2\alpha-1}R_{0,1}^2,\\
&L_+ \varphi=\dfrac{(2\alpha+1)a_\alpha}{2^{\alpha+1}}Q^{2\alpha}.
\end{aligned}
\end{equation*}
We remark that the correction profiles are chosen so as to cancel the leading-order errors arising later from modulation and interaction between the two solitary waves. And the constant $C_a$ is determined by requiring the first-order terms in the expansion of the mass of our approximate profile to vanish.

The two-soliton profile is then defined by $P(y,\vec{p})=P_1+P_2$. Substituting $P$ into the renormalized equation \eqref{eq2.1} natually leads to the error term:
$$\E_P\triangleq iP_s-D^\alpha P-P+|P|^{2\alpha}P-i\left(\frac{\lambda_s}{\lambda}\right)\Lambda P-(\gamma_s-1)P. $$

The following lemma gives the decomposition of $\E_P$ into modulation terms and higher-order remainders.

\begin{lem}\label{lem2.1}
$\E_P$ can be decomposed as
\begin{equation*}
\E_P(y)=\sum_{k=1}^2\left[\vec{m}_a^k\cdot\vec{E}\right](y-z_k)+\sum_{k=1}^2\Psi_k(y-z_k)+\Psi(y),
\end{equation*}
where
$$\vec{m}_{a}^{k}=\begin{bmatrix}b+\frac{\lambda_s}{\lambda}\\(z_k)_s+\frac{\lambda_s}{\lambda}z_k-\beta_k\\ \gamma_s-1\\ b_s+\frac{\alpha}{2}b^2-a\\ (\beta_k)_s+b\beta_k\end{bmatrix},\quad \vec{E}=\begin{bmatrix}-i\Lambda Q\\ -i\nabla Q\\ -Q\\ -R_{1,0}\\ -R_{0,1}\end{bmatrix}.$$
Moreover, $\Psi_k$ and $\Psi$ satisfy
\begin{equation}
\begin{aligned}
|\Psi_k(y)|+|\nabla\Psi_k(y)|\lesssim \left[|b|+|\beta|+z^{-\frac{\alpha+1}{2}}+|\vec{m}_a^k|^{\frac{1}{2}}\right]^3\cdot \dfrac{1}{1+|y|^{\alpha+1}},\\
\|\Psi\|_{H^1}+\|\nabla\Psi\|_{L^\infty}\lesssim \left[|b|+|\beta|+z^{-\frac{\alpha+1}{2}}\right]^3+z^{-(\alpha+1)(1+\delta^*)},
\end{aligned}
\end{equation}
where $\delta^*=\min \{\frac{\beta_0}{\alpha+1}-1,\frac{\beta_1}{\alpha+2}-1,\frac{1}{4}\}>0.$
\end{lem}

\begin{proof}
We devide the proof as follows.

Step 1: Error terms for $P_k$. Set
$$G_k(y)=(\Re P_k)(y+z_k)-Q(y),\quad F_k(y)=(\Im P_k)(y+z_k)$$
and define the error terms for $P_k$:
$$\E_{P_k}=i(P_k)_s-D^\alpha P_k-P_k+|P_k|^{2\alpha}P_k-i\left(\frac{\lambda_s}{\lambda}\right)\Lambda P_k-(\gamma_s-1)P_k.$$
A direct computation gives
\begin{equation*}
i(P_k)_s=\Big[-i(z_k)_s\nabla Q +(z_k)_s\nabla F_k-(F_k)_s-i(z_k)_s\nabla G_k+i(G_k)_s\Big](y-z_k),
\end{equation*}

\begin{equation*}
\begin{aligned}
&-D^\alpha P_k-P_k+|P_k|^{2\alpha}P_k\\
=&\Big[-ib(L_-R_{1,0})-i\beta_k(L_-R_{0,1})-b^2(L_+R_{2,0})-b\beta_k(L_+R_{1,1})-\beta_k^2(L_+R_{0,2})\\
-&a(L_+\rho)-z^{-(1+\alpha)}(L_+\varphi)\Big](y-z_k)+\Big[\alpha Q^{2\alpha-1}F_k^2+(2\alpha^2+\alpha)Q^{2\alpha-1}G_k^2\\
+&2\alpha i Q^{2\alpha-1}G_kF_k\Big](y-z_k)+O(|G_k+iF_k|^3),
\end{aligned}
\end{equation*}
\begin{equation*}
\begin{aligned}
-i\left(\frac{\lambda_s}{\lambda}\right)\Lambda P_k=&\Big[-i\left(\frac{\lambda_s}{\lambda}\right)\Lambda Q -i\left(\frac{\lambda_s}{\lambda}\right)z_k\nabla Q+\left(\frac{\lambda_s}{\lambda}+b\right)\Lambda F_k-b\Lambda F_k\\
-&i\left(\frac{\lambda_s}{\lambda}\right)\Lambda G_k-i\left(\frac{\lambda_s}{\lambda}\right)z_k\nabla G_k+\left(\frac{\lambda_s}{\lambda}\right)z_k\nabla F_k\Big](y-z_k),\\
-(\gamma_s-1)P_k=&\Big[-(\gamma_s-1)Q-(\gamma_s-1)(G_k+iF_k) \Big](y-z_k).
\end{aligned}
\end{equation*}
Combining the four equations above, we obtain
\begin{equation}\label{eq2.4}
\E_{P_k}(y)=\left[\vec{m}_a^k\cdot\vec{E}\right](y-z_k)+\left[\Psi_k-\frac{(2\alpha+1)a_\alpha}{2^{\alpha+1}}Q^{2\alpha}z^{-(1+\alpha)}\right](y-z_k),
\end{equation}
where
\begin{equation*}
\begin{aligned}
\Psi_k(y)=&\left((z_k)_s+\frac{\lambda_s}{\lambda}z_k-\beta_k\right)\nabla F_k-i\left((z_k)_s+\frac{\lambda_s}{\lambda}z_k\right)\nabla G_k +i(G_k)_s\\
+&\left(b+\frac{\lambda_s}{\lambda}\right)\Lambda F_k
-i\left(\frac{\lambda_s}{\lambda}\right)\Lambda G_k+(2\alpha^2+\alpha)Q^{2\alpha-1}G_k^2\\
&+2\alpha iQ^{2\alpha-1}G_kF_k-(\gamma_s-1)(G_k+iF_k)+O(|G_k+iF_k|^3).
\end{aligned}
\end{equation*}
Using the decay of $Q$, $\rho$, $\varphi$ and $R_{j,k}$, it is easy to check that
$$|\Psi_k(y)|+|\nabla\Psi_k(y)|\lesssim \left[|b|+|\beta|+z^{-\frac{\alpha+1}{2}}+|\vec{m}_a^k|^{\frac{1}{2}}\right]^3\cdot \dfrac{1}{1+|y|^{\alpha+1}}.$$

Step 2: Error terms for $P$. By \eqref{eq2.4} and definition of $P$, we have
\begin{align*}
\E_P(y)=&\E_{P_1}+\E_{P_2}+\Big(|P_1+P_2|^{2\alpha}(P_1+P_2)-|P_1|^{2\alpha}P_1-|P_2|^{2\alpha}P_2\Big)\\
=&\sum_{k=1}^2\left[\vec{m}_a^k\cdot\vec{E}\right](y-z_k)+\sum_{k=1}^2\Psi_k(y-z_k)+\Psi(y),
\end{align*}
where
\begin{equation*}
    \begin{aligned}
        \Psi(y)=&\Big[|P_1+P_2|^{2\alpha}(P_1+P_2)-|P_1|^{2\alpha}P_1-|P_2|^{2\alpha}P_2\Big](y)\\
        -&\frac{(2\alpha+1)a_\alpha}{2^{\alpha+1}}z^{-(\alpha+1)}\Big[Q^{2\alpha}(y-z)+Q^{2\alpha}(y+z)\Big].
    \end{aligned}
\end{equation*}
Step 3: Estimate for $\Psi$. Write $M(y)=\frac{1}{1+|y-z|^{\alpha+1}}+\frac{1}{1+|y+z|^{\alpha+1}}$. Using decay of $Q$, $\rho$, $\varphi$ and $R_{j,k}$, we have
\begin{equation*}
\begin{aligned}
|P_k|^{2\alpha}P_k=&\Big[Q^{2\alpha+1}+(2\alpha+1)Q^{2\alpha}G_k+\alpha Q^{2\alpha-1}F_k^2+iQ^{2\alpha}F_k\Big](y-z_k)\\
+&O\left(\left[|b|+|\beta|+z^{-\frac{\alpha+1}{2}}\right]^3M(y)\right)
\end{aligned}
\end{equation*}
and 
\begin{equation*}
\begin{aligned}
|P|^{2\alpha}P=&\Big[Q(y-z)+Q(y+z)\Big]^{2\alpha+1}\\
+&(2\alpha+1)\Big[Q(y-z)+Q(y+z)\Big]^{2\alpha}\Big[G_1(y-z)+G_2(y+z)\Big]\\
+&\alpha\Big[Q(y-z)+Q(y+z)\Big]^{2\alpha-1}\Big[F_1(y-z)+F_2(y+z)\Big]^2\\
+&i\Big[Q(y-z)+Q(y+z)\Big]^{2\alpha}\Big[F_1(y-z)+F_2(y+z)\Big]
\\+&O\left(\left[|b|+|\beta|+z^{-\frac{\alpha+1}{2}}\right]^3M(y)\right)\\
=&\Big[Q(y-z)+Q(y+z)\Big]^{2\alpha+1}+(2\alpha+1)\sum_{k=1}^2\Big[Q^{2\alpha}G_k\Big](y-z_k)\\
+&\alpha\sum_{k=1}^2\Big[Q^{2\alpha-1}F_k^2\Big](y-z_k)+i\sum_{k=1}^2\Big[Q^{2\alpha}F_k\Big](y-z_k)\\
+&O\left(\left[|b|+|\beta|+z^{-\frac{\alpha+1}{2}}\right]^3M(y)\right),
\end{aligned}
\end{equation*}
where in the last step we used the fact that, for any $A,B\in\{Q,\rho,\varphi,R_{i,j}\}$, there holds $|A(y-z)B(y+z)|\lesssim z^{-(\alpha+1)}M(y)$. It follows that
\begin{equation}\label{eq2.5}
\begin{aligned}
&|P_1+P_2|^{2\alpha}(P_1+P_2)-|P_1|^{2\alpha}P_1-|P_2|^{2\alpha}P_2\\
=&\Big[Q(y-z)+Q(y+z)\Big]^{2\alpha+1}-Q^{2\alpha+1}(y-z)-Q^{2\alpha+1}(y+z)\\
+&O\left(\left[|b|+|\beta|+z^{-\frac{\alpha+1}{2}}\right]^3M(y)\right).
\end{aligned}
\end{equation}
Write
\begin{equation*}
\begin{aligned}
F(y)=&\Big[Q(y-z)+Q(y+z)\Big]^{2\alpha+1}-Q^{2\alpha+1}(y-z)-Q^{2\alpha+1}(y+z)\\
-&\frac{(2\alpha+1)a_\alpha}{2^{\alpha+1}}z^{-(\alpha+1)}\Big[Q^{2\alpha}(y-z)+Q^{2\alpha}(y+z)\Big].
\end{aligned}
\end{equation*}
For $y\in [z-z^{\delta^*},z+z^{\delta^*}]$, we have
$$\Big[Q(y-z)+Q(y+z)\Big]^{2\alpha+1}-Q^{2\alpha+1}(y-z)=(2\alpha+1)Q^{2\alpha}(y-z)Q(y+z)+O\left(z^{-(2\alpha+2)}M(y)\right),$$
$$Q^{2\alpha+1}(y+z)=O\left(z^{-(2\alpha+2)}M(y)\right),$$
\begin{align*}
&|Q(y+z)-a_\alpha(2z)^{-(\alpha+1)}|\\
\leq& |Q(y+z)-a_\alpha (y+z)^{-(1+\alpha)}|+|a_\alpha (y+z)^{-(1+\alpha)}-a_\alpha (2z)^{-(1+\alpha)}|\\
\lesssim & z^{-\beta_0}+z^{-(\alpha+2)+\delta^*}\lesssim z^{-(\alpha+1)(1+\delta^*)},
\end{align*}
thus
$$|F(y)|\lesssim z^{-(\alpha+1)(1+\delta^*)}M(y),\quad \forall y\in [z-z^{\delta^*},z+z^{\delta^*}].$$
For $z^{\delta^*}\leq |y-z|\leq z$, we have
\begin{align*}
&\Big[Q(y-z)+Q(y+z)\Big]^{2\alpha+1}-Q^{2\alpha+1}(y-z)\\
=&(2\alpha+1)Q^{2\alpha}(y-z)Q(y+z)+O\left(z^{-(2\alpha+2)}M(y)\right)\\
\lesssim& Q(y-z)z^{-(\alpha+1)}M(y)+O\left(z^{-(2\alpha+2)}M(y)\right)\\
=&O\left(z^{-(\alpha+1)(1+\delta^*)}M(y)\right),
\end{align*}
$$Q^{2\alpha+1}(y+z)\lesssim z^{-2(\alpha+1)}M(y),$$
$$Q^{2\alpha}(y-z)+Q^{2\alpha}(y+z)\lesssim z^{-\delta^*(\alpha+1)}M(y),$$
thus
$$|F(y)|\lesssim z^{-(\alpha+1)(1+\delta^*)}M(y),\quad \forall z^{\delta^*}\leq |y-z|\leq z.$$
Finally, for $y\geq 2z$, the decay property of $Q$ directly yields $|F(y)|\lesssim z^{-2(\alpha+1)}M(y)$. Since $F(y)$ is even, we conclude that
\begin{equation}\label{eq2.6}
|F(y)|\lesssim z^{-(\alpha+1)(1+\delta^*)}M(y).
\end{equation}
Combining \eqref{eq2.5}) and \eqref{eq2.6}, we obtain
$$\|\Psi\|_{L^\infty}+\|\Psi\|_{L^2}\lesssim \left[|b|+|\beta|+z^{-\frac{\alpha+1}{2}}\right]^3+z^{-(\alpha+1)(1+\delta^*)}.$$
Similarly, we can obtain
$$\|\nabla\Psi\|_{L^\infty}+\|\nabla\Psi\|_{L^2}\lesssim \left[|b|+|\beta|+z^{-\frac{\alpha+1}{2}}\right]^3+z^{-(\alpha+1)(1+\delta^*)}.$$
\end{proof}

\section{Backwards uniform estimates}

For $\vec{p}^{in}=(\lambda^{in},z^{in},b^{in},\beta^{in},\gamma^{in})=(\lambda^{in},z^{in},b^{in},0,0)$ with $\lambda^{in}+|b^{in}|\ll 1$ and $z^{in}\gg 1$, let $u(t)$ be the solution to (\ref{eq1.1}) with initial data
$$u(t^{in},x)=\frac{1}{(\lambda^{in})^{\frac{1}{2}}}P(\frac{x}{\lambda^{in}},\vec{p}^{in}).$$
By standard modulation argument, there exists a time interval $(t^{mod},t^{in}]$ on which $u(t)$ exists and admits decomposition
\begin{equation}\label{eq3.1}
u(t,x)=\dfrac{e^{i\gamma(t)}}{\lambda^{\frac{1}{2}}(t)}\left(P+\epsilon\right)(t,y),\quad y=\dfrac{x}{\lambda(t)},\quad \forall t\in(t^{mod},t^{in}],
\end{equation}
where $\vec{p}(t)=(\lambda(t),z(t),b(t),\beta(t),\gamma(t))$ is a $C^1$ function on $(t^{mod},t^{in}]$ with initial data $\vec{p}(t^{in})=\vec{p}^{in}$ and error term $\epsilon(y)$ is subject to orthogonality conditions
\begin{equation}\label{eq3.2}
\langle\epsilon(y-z),R_{1,0}\rangle=\langle\epsilon(y-z),R_{0,1}\rangle=\langle\epsilon(y-z),i\rho\rangle=\langle\epsilon(y-z),i\nabla Q\rangle=\langle\epsilon(y-z),i\Lambda Q\rangle=0
\end{equation}

We shall work in the rescaled time variable. More precisely, for $s^{in}\gg 1$, we set
$$s=s(t)=s^{in}-\int_t^{t^{in}}\dfrac{1}{\lambda^{\alpha}(\tau)}\,d\tau.$$

Fix $0<\delta\ll \delta^*<1$, we claim the following uniform backward estimates.

\begin{lem}\label{lem3.1}
There exists $s_0\gg 1$ depending only on $\alpha$ such that for all $s^{in}>s_0$, there exists a choice of parameters $\vec{p}^{in}$ with
\begin{equation}\label{eq3.3}
\begin{aligned}
&\left|\sqrt{\frac{2}{C_a}}\frac{1}{\alpha+1}(z^{in})^{\frac{\alpha+1}{2}}-s^{in}\right|\leq (s^{in})^{(1-\frac{15}{16}\delta)},\quad\lambda^{in}=(s^{in})^{-\frac{2}{\alpha+1}},\\
&\frac{1}{2}(b^{in})^2-C_a(z^{in})^{-1}=0,\quad \beta^{in}=\gamma^{in}=0,
\end{aligned}
\end{equation}
such that the corresponding solution $u(t)$ and $\vec{p}(t)$ described above exists on the rescaled time interval $[s_o,s^{in}]$ and satisfy
\begin{equation}\label{eq3.4}
\begin{aligned}
\left| z(s)-\left(\frac{(\alpha+1)^2C_a}{2}\right)^{\frac{1}{\alpha+1}}s^{\frac{2}{\alpha+1}}\right|\lesssim s^{\frac{2}{\alpha+1}-\frac{15}{16}\delta}\\
\left|\lambda(s)-s^{-\frac{2}{\alpha+1}}\right|\lesssim s^{-\left(\frac{2}{\alpha+1}+\frac{7}{8}\delta\right)}\\
\left|b(s)-\frac{2}{\alpha+1}s^{-1}\right|\lesssim s^{-\left(1+\frac{7}{8}\delta\right)}
\end{aligned}
\end{equation}
for all $s\in [s_o,s^{in}]$.
\end{lem}
\subsection{Bootstrap settings}
We prove Lemma \ref{lem3.1} by a bootstrap argument. More precisely, we assume the following estimates on a backward time interval:
\begin{equation}\label{eq3.5}
\begin{aligned}
&|\vec{m}_{a}^{1}|\leq s^{-2},\quad \frac{1}{\alpha+1}s^{-1}\leq b(s)\leq \frac{4}{\alpha+1}s^{-1},\quad |\beta|\leq s^{-1},\\
&|\langle\epsilon,P\rangle|\leq s^{-\left(2+\frac{5}{4}\delta\right)},\quad \|\epsilon(s)\|_{H^{\frac{\alpha}{2}}}\leq s^{-(1+\delta)},\quad \left|\sqrt{\frac{2}{C_a}}\frac{1}{\alpha+1}z^{\frac{\alpha+1}{2}}-s\right|\leq s^{1-\frac{15}{16}\delta}
\end{aligned}
\end{equation}
Define
\begin{equation}\label{eq3.6}
s^{*}=\inf \{\tau\in[s_0,s^{in}]:(\ref{eq3.5}) \text{ holds on }[\tau,s^{in}]\}
\end{equation}
The bootstrap assumptions \eqref{eq3.5}, together with the estimates established in the previous section, immediately yield the following estimates:
\begin{equation}\label{eq3.7}
\begin{aligned}
|b|+|\beta|+|z^{-\frac{\alpha+1}{2}}|\lesssim s^{-1},\quad |\langle\epsilon,Q(y-z)\rangle|\lesssim s^{-(2+\delta)},\\
\|\Psi_k\|_{H^1}+\|\nabla \Psi_k\|_{L^\infty}\lesssim s^{-3},\quad \|\Psi\|_{H^1}+\|\nabla\Psi\|_{L^\infty}\lesssim s^{-(2+\delta^*)}
\end{aligned}
\end{equation}
Under these bootstrap assumptions, we establish the following improved estimates.
\begin{lem}\label{lem3.2}
The following estimates hold on $[s^*,s^{in}]$:
\begin{equation}\label{eq3.8}
|\vec{m}_a^1|\lesssim s^{-(2+\delta)},
\end{equation}

\begin{equation}\label{eq3.9}
\left|b-\frac{2}{\alpha+1}s^{-1}\right|\leq s^{-(1+\frac{7}{8}\delta)},
\end{equation}

\begin{equation}\label{eq3.10}
|\beta|\leq s^{-(1+\frac{3}{4}\delta)},
\end{equation}

\begin{equation}\label{eq3.11}
|\langle\epsilon,P\rangle|\lesssim s^{-(2+\frac{3}{2}\delta)},
\end{equation}

\begin{equation}\label{eq3.12}
|\lambda-s^{-\frac{2}{\alpha+1}}|\lesssim s^{-(\frac{2}{\alpha+1}+\frac{7}{8}\delta)},
\end{equation}

\begin{equation}\label{eq3.13}
\|\epsilon\|_{H^{\frac{\alpha}{2}}}\lesssim s^{-(1+\frac{9}{8}\delta)}.
\end{equation}
Moreover, there exists a suitable choice of $z^{in}$ satisfying (\ref{eq3.3}) such that $s^*=s_0$.
\end{lem}

\subsection{Modulation estimates}
In this subsection, we derive the modulation estimates needed to improve the bootstrap assumptions. The estimates for $\vec{m}_a^1$, $b$, $\beta$, $\langle\epsilon,P\rangle$ and $\lambda$ will be obtained one by one in the subsequent subsections.
\subsubsection{Estimates for $\vec{m}_a^1$}
To estimate $\vec{m}_a^1$, we first establish an equation for the error term and derive a general modulation identity, which will then be used to control $\vec{m}_a^1$.
By (\ref{eq2.1}), the equation for $\epsilon$ is
\begin{equation}\label{eq3.14}
i\epsilon_s-D^\alpha \epsilon-\epsilon+[|P+\epsilon|^{2\alpha}(P+\epsilon)-|P|^{2\alpha}P]-i(\frac{\lambda_s}{\lambda})\Lambda\epsilon-(\gamma_s-1)\epsilon+\E_P=0.
\end{equation}
Let $\eta(y)=\epsilon(y+z)$, $\tilde{P}=P(y+z)$, then $\eta$ satisfies
\begin{equation}\label{eq3.15}
\begin{aligned}
0=&i\eta_s-D^\alpha\eta-\eta+[|\tilde{P}+\eta|^{2\alpha}(\tilde{P}+\eta)-|\tilde{P}|^{2\alpha}\tilde{P}]\\
+&(\frac{\lambda_s}{\lambda})(-i\Lambda\eta)+(z_s+(\frac{\lambda_s}{\lambda})z)(-i\nabla\eta)+(\gamma_s-1)\eta+\E_P(y+z).
\end{aligned}
\end{equation}

We next derive a modulation identity that will be used repeatedly below. More precisely, for any $A,B\in\{0,R_{1,0},R_{0,1},Q,\nabla Q,\Lambda Q,\rho\}$, we claim that
\begin{equation}\label{eq3.16}
\frac{d}{ds}\langle\eta,A+iB\rangle=\langle\eta,iL_-A-L_+B\rangle-\vec{m}^1_a\cdot\langle \vec{E},iA-B\rangle+O(s^{-(2+\delta)}),\quad \forall s\in[s^*,s^{in}].
\end{equation}
Indeed, differentiating $\langle\eta,A+iB\rangle$ and using \eqref{eq3.15}, we obtain
\begin{align*}
\frac{d}{ds}\langle\eta,A+iB\rangle=&\langle i\eta_s,iA-B\rangle\\
=&\langle\eta,iL_-A-L_+B\rangle-\langle|\tilde{P}+\eta|^{2\alpha}(\tilde{P}+\eta)-|\tilde{P}|^{2\alpha}\tilde{P}-(2\alpha+1)Q^{2\alpha}\eta_1\\
-&iQ^{2\alpha}\eta_2,iA-B \rangle-\langle(\frac{\lambda_s}{\lambda})(-i\Lambda\eta)+(z_s+(\frac{\lambda_s}{\lambda})z)(-i\nabla\eta)\\
+&(\gamma_s-1)\eta,iA-B \rangle-\langle \E_P(y+z),iA-B\rangle\\
\triangleq& \langle\eta,iL_-A-L_+B\rangle-A_1-A_2-A_3
\end{align*}
We estimate these three terms separately. First we consider $A_1$, by bootstrap assumptions \eqref{eq3.5}, together with the bounds on $G_k$ and $F_k$, we have
\begin{equation*}
\begin{aligned}
&|P+\epsilon|^{2\alpha}(P+\epsilon)-|P|^{2\alpha}P\\
=&(2\alpha+1)\Big[Q^{2\alpha}(y-z)+Q^{2\alpha}(y+z)\Big]\epsilon_1(y)\\
+&i\Big[Q^{2\alpha}(y-z)+Q^{2\alpha}(y+z)\Big]\epsilon_2(y)+O(s^{-(2+\delta)}).
\end{aligned}
\end{equation*}
It follows that
\begin{align*}
A_1=&\langle|\tilde{P}+\eta|^{2\alpha}(\tilde{P}+\eta)-|\tilde{P}|^{2\alpha}\tilde{P}-(2\alpha+1)Q^{2\alpha}\eta_1-iQ^{2\alpha}\eta_2,iA-B \rangle\\
=&\langle (2\alpha+1)Q^{2\alpha}(y+2z)\eta_1(y)+iQ^{2\alpha}(y+2z)\eta_2(y),iA-B\rangle+O(s^{-(2+\delta)})\\
=&O(s^{-(2+\delta)}).
\end{align*}
For $A_2$, the bootstrap assumptions immediately give
\begin{equation*}
|A_2|=|\langle(\frac{\lambda_s}{\lambda})(-i\Lambda\eta)+(z_s+(\frac{\lambda_s}{\lambda})z)(-i\nabla\eta)+(\gamma_s-1)\eta,iA-B \rangle|=O(s^{-(2+\delta)})
\end{equation*}
Finally, for $A_3$, using \eqref{eq3.7} together with $\vec{m}^2_a\cdot\langle \vec{E}(y+2z),iA-B\rangle=O(s^{-3})$, we obtain
\begin{equation*}
A_3=\langle \E_P(y+z),iA-B\rangle=\vec{m}^1_a\cdot \langle\vec{E},iA-B\rangle+O(s^{-(2+\delta^*)}).
\end{equation*}
Gathering the above three estimates and requiring $\delta\ll \delta^*$, we conclude (\ref{eq3.16}).

We now use the modulation identity \eqref{eq3.16} together with the orthogonality conditions \eqref{eq3.2} to derive \eqref{eq3.8}. 

Taking $(A,B)=(R_{1,0},0),(R_{0,1},0),(0,\nabla Q),(0,\Lambda Q),(0,\rho)$ respectively, we obtain
$$|b+\frac{\lambda_s}{\lambda}|\langle L_-R_{1,0},R_{1,0}\rangle=O(s^{-(2+\delta)})$$
$$|z_s+(\frac{\lambda_s}{\lambda})z-\beta|\langle L_-R_{0,1},R_{0,1}\rangle=O(s^{-(2+\delta)})$$
$$|\beta_s+b\beta|\langle L_-R_{0,1},R_{0,1}\rangle=O(s^{-(2+\delta)})$$
$$(b_s+\frac{\alpha}{2}b-a)\langle L_-R_{1,0},R_{1,0}\rangle=\langle\eta,Q\rangle+O(s^{-(2+\delta)})$$
$$(\gamma_s-1)\langle L_-R_{1,0},R_{1,0}\rangle+(b_s+\frac{\alpha}{2}b-a)\langle R_{1,0},\rho \rangle=O(s^{-(2+\delta)})$$
\eqref{eq3.8} then follows from \eqref{eq3.7} and $L_->0$ on $Q^\perp$.

\subsubsection{Estimate for $b$}
We turn to estimates for $b$ in this subsubsection. Combining \eqref{eq3.8} with the definition of $a$, we obtain
$$|b_s+\frac{\alpha}{2}b^2+C_az^{-(\alpha+1)}|\lesssim s^{-(2+\delta)}.$$
Moreover, the bootstrap assumptions \eqref{eq3.5} and the preliminary bounds \eqref{eq3.7} yield
$$|bz^\alpha|+|z_sz^{\alpha-1}|\lesssim s^{\frac{\alpha-1}{\alpha+1}},\quad |bz^\alpha-z_sz^{\alpha-1}|\lesssim s^{-\frac{3-\alpha}{\alpha+1}}.$$
Multiplying the preceding inequality by $bz^\alpha$ and using the above bounds, we deduce
$$|b_sbz^\alpha+\frac{\alpha}{2}b^2z_sz^{\alpha-1}+C_az_sz^{-2}|\lesssim s^{-(1+\frac{2}{\alpha+1}+\delta)}.$$
Integrating on $[s,s^{in}]$ and using the initial relation \eqref{eq3.3}, we obtain
\begin{equation}\label{eq3.17}
|\frac{1}{2}b^2z^{\alpha}-C_az^{-1}|\lesssim s^{-(\frac{2}{\alpha+1}+\delta)}.
\end{equation}
The desired estimate \eqref{eq3.9} then follows from \eqref{eq3.3}.

\subsubsection{Estimates for $\beta$}
Next, we estimate the translation parameter $\beta$. From \eqref{eq3.8} and \eqref{eq3.9}, we have

\begin{align*}
    |(s^{\frac{2}{\alpha+1}}\beta)_s|=&s^{\frac{2}{\alpha+1}}|\beta_s+\frac{2}{\alpha+1}s^{-1}\beta|\\
    \leq& s^{\frac{2}{\alpha+1}}\left(\left|\beta_s+b\beta\right|+\left|\beta(b-\frac{2}{\alpha+1}s^{-1})\right|\right)\lesssim s^{-(2-\frac{2}{\alpha+1}+\frac{7}{8}\delta)}.
\end{align*}
Integrating on $[s,s^{in}]$ and recalling \eqref{eq3.3}, we obtain
$$|s^{\frac{2}{\alpha+1}}\beta|\lesssim s^{-(1-\frac{2}{\alpha+1}+\frac{7}{8}\delta)},$$
which implies \eqref{eq3.10} immediately.

\subsubsection{Estimates for $\langle\epsilon,P\rangle$}
We estimate the projection $\langle\epsilon,P\rangle$ in this subsection. The key point is to first determine the mass of the approximate profile $P$ with sufficient precision. Under the bootstrap assumptions \eqref{eq3.5}, we claim that
\begin{equation}\label{eq3.18}
\|P\|_{L^2}=2\|Q\|^2_{L^2}+O(s^{-(2+\frac{3}{2}\delta)}).
\end{equation}

A direct expansion of the mass, together with \eqref{eq3.7}, gives
\begin{equation}\label{eq3.19}
\begin{aligned}
\|P\|_{L^2}^2=&2\|Q\|^2+2\int_\R Q(y-z)Q(y+z)\,dy +4b^2\int_\R QR_{2,0}+\frac{1}{2}R_{1,0}^2\,dy\\
+&4\beta^2\int_\R QR_{0,2}+\frac{1}{2}R_{0,1}^2\,dy+4a\int_\R \rho Q\,dy +4z^{-(1+\alpha)}\int_\R \varphi Q\,dy+O(s^{-3}).
\end{aligned}
\end{equation}

Using the decay of $Q$, it is easy to check
\begin{equation}\label{eq3.20}
\begin{aligned}
\int_\R Q(y-z)Q(y+z)\,dy=&\left(\frac{a_\alpha}{2^\alpha}\int_\R Q(y)\,dy\right)z^{-(1+\alpha)}+O(z^{-\beta_0})\\
=&\left(\frac{a_\alpha}{2^\alpha}\int_\R Q(y)\,dy\right)z^{-(1+\alpha)}+O(s^{-(2+\delta^*)}).
\end{aligned}
\end{equation}

For the contribution involving $R_{2,0}$, since $L_+\Lambda Q=-\alpha Q$, we obtain
\begin{equation}\label{eq3.21}
\begin{aligned}
(2R_{2,0},Q)=&-\frac{2}{\alpha}(R_{2,0},L_+\Lambda Q)\\
=&-\frac{2}{\alpha}(\alpha Q^{2\alpha-1}R_{1.0}^2-\Lambda R_{1,0}+\frac{\alpha}{2}R_{1,0},\Lambda Q)\\
=&-\frac{2}{\alpha}(\alpha Q^{2\alpha-1}R_{1,0}^2,\Lambda Q)+(\frac{2}{\alpha}\Lambda R_{1,0}-R_{1,0},L_-R_{1,0})\\
=&-2(Q^{2\alpha-1}R_{1,0}^2,\Lambda Q)+(\frac{2}{\alpha}\Lambda R_{1,0}-R_{1,0},R_{1,0}-Q^{2\alpha}R_{1,0})\\
=&\int_\R -(2yQ^{2\alpha-1}Q^\prime R_{1,0}^2+\frac{1}{\alpha}Q^{2\alpha}R_{1,0}^2+\frac{2}{\alpha}yQ^{2\alpha}R_{1,0}R_{1,0}^\prime)\,dy-(R_{1,0},R_{1,0})\\
=&-(R_{1,0},R_{1,0}).
\end{aligned}
\end{equation}
Similar computations yield
\begin{equation}\label{eq3.22}
\begin{aligned}
(2R_{0,2},Q)=&-\frac{2}{\alpha}(R_{0,1}^\prime+\alpha Q^{2\alpha-1}R_{0,1}^2,\Lambda Q)\\
=&-2(Q^{2\alpha-1}R_{0,1}^2,\Lambda Q)-\frac{2}{\alpha}(\Lambda R_{0,1}-R_{0,1},Q^\prime)\\
=&-2(Q^{2\alpha-1}R_{0,1}^2,\Lambda Q)+(\frac{2}{\alpha}\Lambda R_{0,1}-R_{0,1},L_-R_{0,1})-(\frac{2}{\alpha}-1)(R_{0,1},L_-R_{0,1})\\
=&-(R_{0,1},R_{0,1})-(\frac{2}{\alpha}-1)(R_{0,1},L_-R_{0,1}),
\end{aligned}
\end{equation}
\begin{equation}\label{eq3.23}
(\rho,Q)=-\frac{1}{\alpha}(\rho,L_+\Lambda Q)=\frac{1}{\alpha}(R_{1,0},\Lambda Q)=\frac{1}{\alpha}(R_{1,0},L_-R_{1,0}),
\end{equation}
and 
\begin{equation}\label{eq3.24}
(\varphi,Q)=-\frac{1}{\alpha}(L_+\varphi,\Lambda Q)=-\frac{a_\alpha(2\alpha+1)}{\alpha 2^{1+\alpha}}(Q^{2\alpha},\Lambda Q)=-\frac{a_\alpha(2\alpha-1)}{\alpha 2^{2+\alpha}}\int_\R Q(y)\,dy.
\end{equation}

Inserting \eqref{eq3.20}-\eqref{eq3.24} and \eqref{eq3.10} into \eqref{eq3.19}, we obtain
\begin{equation*}
\|P\|_{L^2}^2=2\|Q\|_{L^2}^2+\left[\frac{a_\alpha}{\alpha 2^\alpha}\int_\R Q(y)\,dy-\frac{4C_a}{\alpha}\langle L_-R_{1,0},R_{1,0}\rangle\right]z^{-(1+\alpha)}+O(s^{-(2+\frac{3}{2}\delta)}),
\end{equation*}
and \eqref{eq3.18} follows from the definition of $C_a$.

We can now return to the estimate for $\langle\epsilon,P\rangle$. By mass conservation law and decomposition of $u$, we have
\begin{equation*}
2\|Q\|_{L^2}^2=\|(P+\epsilon)(s)\|_{L^2}^2=2\|Q\|_{L^2}^2+2\langle\epsilon,P\rangle+\|\epsilon\|_{L^2}^2.
\end{equation*}
Using \eqref{eq3.18} and bootstrap assumption $\|\epsilon(s)\|_{H^{\frac{\alpha}{2}}}\leq s^{-(1+\delta)}$, we obtain
\begin{equation*}
    2\|Q\|_{L^2}^2=2\|Q\|_{L^2}^2+2\langle\epsilon,P\rangle+O(s^{-(2+\frac{3}{2}\delta)}),
\end{equation*}
which implies \eqref{eq3.11} immediately.

\subsubsection{Estimates for $\lambda$}
It remains to control the scaling parameter $\lambda$. Combining bootstrap assumption \eqref{eq3.5} and the improved estimate \eqref{eq3.9}, we find
$$|\frac{\lambda_s}{\lambda}+\frac{2}{\alpha+2}s^{-1}|\lesssim s^{-(1+\frac{7}{8}\delta)}.$$
Integrating on $[s,s^{in}]$ and using \eqref{eq3.3}, we obtain
$$|\ln \lambda+\frac{2}{\alpha+1}\ln s|\lesssim s^{-\frac{7}{8}\delta},$$
which clearly yields (\ref{eq3.12}).

\subsection{Energy estimates}
In this subsection, we establish the energy estimate for the error term $\epsilon$. We first introduce the quadratic form associated with the linearized operator $H$ and consider suitable localized virial functionals $J_k$. The former provides a standard coercivity, while the latter are used to overcome the lack of a suitable monotonicity property in the evolution of the quadratic energy. Combining these two ingredients, we construct a functional $F$ with a favorable evolution law and derive the desired estimate for $\epsilon$.
\subsubsection{Energy functional}
Let $\phi_0(y)$ be a smooth odd function satisfying
\begin{equation*}
\phi_0(y)=
\begin{cases}
y,\quad &0\leq y\leq 1,\\
3-e^{-y},\quad &y\geq 2,
\end{cases}
\end{equation*}
and $\phi
_0^\prime\geq 0$. Let $\chi_0(y)$ be a smooth even function satisfying
\begin{equation*}
\chi_0(y)=
\begin{cases}
1,\quad &|y|\leq \frac{1}{2},\\
0,\quad &|y|\geq 1.
\end{cases}
\end{equation*}
We define $\phi^\prime (y)=\phi_0(\frac{y}{z^{\frac{1}{2}}})\chi_0(\frac{y}{z})$. A direct computation then gives the following properties about $\phi^\prime$ and $\phi^{\prime\prime}$:
\begin{equation}\label{eq3.25}
\begin{aligned}
&|\phi^\prime|\lesssim 1,\quad |\phi^{\prime\prime}|\lesssim z^{-\frac{1}{2}},\quad|(\phi^\prime(y-z_k))_s|\lesssim z^{-\frac{1}{2}}|z_s|,\quad \|\phi^{\prime\prime}\|_{H^{\frac{\alpha}{2}}}\lesssim z^{-(\frac{1}{2}+\frac{\alpha}{4})},\\
&\begin{cases}
\phi^{\prime\prime}(y)=z^{-\frac{1}{2}},\quad &\forall |y|\leq z^{\frac{1}{2}},\\
\phi^{\prime\prime}(y)\geq 0,\quad &\forall z^{\frac{1}{2}}\leq |y|\leq \frac{1}{2}z,\\
|\phi^{\prime\prime}(y)|\lesssim z^{-1},\quad &\forall \frac{1}{2}z\leq |y|\leq z,\\
\phi^{\prime\prime}(y)=0,\quad &\forall |y|\geq z.
\end{cases}
\end{aligned}
\end{equation}
These properties will be used below to control the localized virial terms.

Define 
$$H(s)=\frac{1}{2}\left[\int_\R |\epsilon|^2+|D^{\frac{\alpha}{2}}\epsilon|^2\,dy-\frac{1}{\alpha+1}\int_\R |P+\epsilon|^{2\alpha+2}-|P|^{2\alpha+2}-(2\alpha+2)|P|^{2\alpha}\Re (\bar{P}\epsilon)\,dy\right],$$
$$J_k(s)=bz^{\frac{1}{2}}\Im\left(\int_\R \phi(y-z_k)\nabla\epsilon\bar\epsilon\,dy\right),$$
and
$$F(s)=\frac{1}{\lambda^\alpha(s)}\left[H(s)+\frac{1}{2}(J_1(s)+J_2(s))\right].$$

The following localized coercivity estimate will be the key ingredient in establishing the coercivity of $F$.
\begin{lem}\label{lem3.3}
For $s\in[s^*,s^{in}]$, the following localized coercivity estimate holds.
\begin{equation*}
\begin{aligned}
&(1-\mu_0)\int_{\cup_k\{|y-z_k|\leq z^{\frac{1}{2}}\}}|\epsilon|^2+|D^{\frac{\alpha}{2}}\epsilon|^2\,dy-\int_\R\left(Q^{2\alpha}(y-z)+Q^{2\alpha}(y+z)\right)((2\alpha+1)\epsilon_1^2+\epsilon_2^2)\,dy\\
\geq& O(s^{-(2+\frac{\alpha-1}{2\alpha+2})}).
\end{aligned}
\end{equation*}
\end{lem}

\begin{proof}
Let $\tilde\eta(y)=\chi(\frac{y}{z^{\frac{1}{2}}})\eta(y)$, where $\chi(y)=\begin{cases}
1\; &|y|\leq \frac{1}{2}\\
0\; &|y|\geq 1
\end{cases}$ is a smooth cut-off function. Applying the coercivity property \eqref{eq1.3} to $\tilde\eta$, we obtain
\begin{equation}\label{eq3.26}
\begin{aligned}
&(1-\mu_0)\int_\R |\tilde\eta|^2+|D^{\frac{\alpha}{2}}\tilde\eta|^2\,dy-\int_\R Q^{2\alpha}((2\alpha+1)\tilde\eta_1^2+\tilde\eta_2^2)\,dy\\
\geq &-\frac{1}{\mu_0}\left[\langle \tilde\eta,Q\rangle^2+\langle\tilde\eta,R_{1,0}\rangle^2+\langle\tilde\eta,R_{0,1}\rangle^2+\langle\tilde\eta,i\rho\rangle^2\right].
\end{aligned}
\end{equation}

By decay of $Q$, $R_{1,0}$, $R_{0,1}$ and $\rho$, together with the bootstrap assumptions \eqref{eq3.5} and the orthogonality conditions \eqref{eq3.2}, we have
\begin{equation}\label{eq3.27}
|\langle \tilde\eta,Q\rangle|+|\langle\tilde\eta,R_{1,0}\rangle|+|\langle\tilde\eta,R_{0,1}\rangle|+|\langle\tilde\eta,i\rho\rangle|\lesssim\left[\int_{\frac{1}{2}z^{\frac{1}{2}}}^{+\infty}y^{-2(\alpha+1)}\,dy\right]^{\frac{1}{2}}\|\eta\|_{L^2}+|\langle\eta,Q\rangle|\lesssim s^{-\frac{7}{4}},
\end{equation}
and 
\begin{equation}\label{eq3.28}
\left|\int_\R Q^{2\alpha}((2\alpha+1)\eta_1^2+\eta_2^2)\,dy-\int_\R Q^{2\alpha}((2\alpha+1)\tilde\eta_1^2+\tilde\eta_2^2)\,dy\right|\lesssim z^{-\alpha(1+\alpha)}\|\eta\|_{L^2}^2\lesssim s^{-4}.
\end{equation}
It remains to control the error in the fractional derivative caused by the cut-off function. Using the commutator estimate $\|[D^{\frac{\alpha}{2}},g]f\|_{L^2}\lesssim\|f\|_{L^4}\|D^{\frac{\alpha}{2}}g\|_{L^4}$ and the Sobolev embedding, we obtain
\begin{equation*}
\begin{aligned}
    \|D^{\frac{\alpha}{2}}\tilde\eta-\chi(\frac{y}{z^{\frac{1}{2}}})D^{\frac{\alpha}{2}}\eta\|_{L^2}\lesssim& \|D^{\frac{\alpha}{2}}(\chi(\frac{y}{z^{\frac{1}{2}}}))\|_{L^4}\|\eta\|_{L^4}\\
    \lesssim& \|D^{\frac{\alpha}{2}}(\chi(\frac{y}{z^{\frac{1}{2}}}))\|_{H^{\frac{1}{2}}}\|\eta\|_{H^{\frac{1}{2}}}\lesssim s^{-(1+\frac{\alpha-1}{2\alpha+2})}.
\end{aligned}
\end{equation*}
Consequently,
\begin{equation}\label{eq3.29}
\left|\int_\R |\tilde\eta|^2+|D^{\frac{\alpha}{2}}\tilde\eta|^2\,dy-\int_\R\chi^2(\frac{y}{z^{\frac{1}{2}}})(|\eta|^2+|D^{\frac{\alpha}{2}}\eta|^2)\,dy\right|\lesssim s^{-(2+\frac{\alpha-1}{2\alpha+2})}
\end{equation}

Gathering \eqref{eq3.26}-\eqref{eq3.29}, we obtain
\begin{equation*}
(1-\mu_0)\int_\R\chi^2(\frac{y}{z^{\frac{1}{2}}})(|\eta|^2+|D^{\frac{\alpha}{2}}\eta|^2)\,dy-\int_\R Q^{2\alpha}((2\alpha+1)\eta_1^2+\eta_2^2)\,dy\geq O(s^{-(2+\frac{\alpha-1}{2\alpha+2})}).
\end{equation*}
Recall $\eta(y)=\epsilon(y+z)$ and $\epsilon$ is even, the desired estimate follows immediately.
\end{proof}

The following two auxiliary lemmas will also be used below in the estimates of $F$.
\begin{lem}\label{lem5.1}
For $u,v,\phi\in \mathcal{S}(\R)$, we have
\begin{equation*}
\left|\int_\R\bar u\nabla\phi\nabla v\right|\lesssim \|\nabla\phi\|_{W^{1,\infty}}\|u\|_{H^{\frac{1}{2}}}\|v\|_{H^{\frac{1}{2}}}
\end{equation*}
\end{lem}

\begin{proof}
See the proof of Lemma F.1 in \cite{half-wave}.
\end{proof}

\begin{lem}\label{lem5.2}
Let $\alpha\in(1,2)$, for any $a,f\in\mathcal{S}(\R)$, we have
\begin{equation*}
\left|\langle D^\alpha,f^\prime a\rangle-\frac{\alpha-1}{2}\langle D^\alpha f,fa^\prime\rangle\right|\lesssim \|\eta^2 \hat a(\eta)\|_{L^1}\|D^{\alpha-1}f\|_{L^2}\|f\|_{L^2}+\|\eta^{\alpha+1}\hat a(\eta)\|_{L^1}\|f\|_{L^2}^2
\end{equation*}
\end{lem}

\begin{proof}
    See Appendix A.
\end{proof}
We are now in a position to derive the estimates for $F$.
\begin{prop}\label{lem3.4}
The following estimates hold for $s\in[s^*,s^{in}]$.
\begin{enumerate}
\item Coercivity.
$$F(s)\geq \frac{1}{\lambda^\alpha(s)}\left[\frac{\mu_0}{2}\|\epsilon\|_{H^{\frac{\alpha}{2}}}^2+O(s^{-(2+\frac{\alpha-1}{2\alpha+2})})\right].$$
\item Monotonicity.
$$\frac{dF}{ds}\geq \frac{1}{\lambda^\alpha(s)}\left[O(s^{-(3+\frac{11}{4}\delta)})\right].$$
\end{enumerate}
\end{prop}

\begin{proof}
Step 1: Coercivity. We first estimate the quadratic energy $H$. Combining \eqref{eq3.5}, \eqref{eq3.7}, and Lemma \ref{lem3.3}, we obtain
\begin{align*}
H(s)=&\frac{1}{2}\left[\int_\R |\epsilon|^2+|D^{\frac{\alpha}{2}}\epsilon|^2\,dy-\frac{1}{\alpha+1}\int_\R |P+\epsilon|^{2\alpha+2}-|P|^{2\alpha+2}-(2\alpha+2)|P|^{2\alpha}\Re (\bar{P}\epsilon)\,dy\right]\\
=&\frac{1}{2}\left[\int_\R |\epsilon|^2+|D^{\frac{\alpha}{2}}\epsilon|^2\,dy-\int_\R \left(Q^{2\alpha}(y-z)+Q^{2\alpha}(y+z)\right)((2\alpha+1)\epsilon_1^2+\epsilon_2^2)\,dy\right]+O(s^{-3})\\
\geq & \frac{\mu_0}{2}\|\epsilon\|_{H^{\frac{\alpha}{2}}}^2+O(s^{-(2+\frac{\alpha-1}{2\alpha+2})}).
\end{align*}
On the other hand, by \eqref{eq3.5}, \eqref{eq3.7}, and \eqref{eq3.25}, together with Lemma \ref{lem5.1}, each localized virial functional satisfies
$$|J_k|\lesssim |bz^{\frac{1}{2}}|\|\phi^\prime\|_{W^{1,\infty}}\|\epsilon\|_{H^{\frac{1}{2}}}^2\lesssim s^{-(2+\frac{\alpha}{\alpha+1})}.$$
Therefore, the virial contributions are of lower order, and consequently
$$F(s)\geq \frac{1}{\lambda^\alpha(s)}\left[\frac{\mu_0}{2}\|\epsilon\|_{H^{\frac{\alpha}{2}}}^2+O(s^{-(2+\frac{\alpha-1}{2\alpha+2})})\right].$$

Step 2: $\frac{dH}{ds}$. Differentiating $H$ with respect to $s$, we decompose its derivative into two contributions:
\begin{align*}
\frac{dH}{ds}=&\langle \epsilon_s,D^\alpha \epsilon+ \epsilon-(|P+\epsilon|^{2\alpha}(P+\epsilon)-|P|^{2\alpha}P)\rangle\\
-&\langle P_s,|P+\epsilon|^{2\alpha}(P+\epsilon)-|P|^{2\alpha}P-(\alpha+1)|P|^{2\alpha}\epsilon-\alpha\bar P^{\alpha-1}P^{\alpha+1}\bar\epsilon\rangle\\
\triangleq & B_1-B_2.
\end{align*}
We first consider $B_1$. Substituting the equation for $\epsilon$ and using \eqref{eq3.14}, \eqref{eq3.5} and \eqref{eq3.7}, we obtain
\begin{align*}
B_1=&\langle \epsilon_s,D^\alpha \epsilon+ \epsilon-(|P+\epsilon|^{2\alpha}(P+\epsilon)-|P|^{2\alpha}P)\rangle\\
=&\left(\frac{\lambda_s}{\lambda}\right)\langle \Lambda\epsilon,D^\alpha \epsilon+ \epsilon-(|P+\epsilon|^{2\alpha}(P+\epsilon)-|P|^{2\alpha}P)\rangle\\
+&\langle i\E_P,D^\alpha \epsilon+ \epsilon-(\alpha+1)|P|^{2\alpha}\epsilon-\alpha \bar P^{\alpha-1}P^{\alpha+1}\bar\epsilon\rangle+O(s^{-4}).
\end{align*}
Since 
$$\langle \Lambda\epsilon, D^\alpha \epsilon\rangle=\frac{\alpha}{2}\|D^{\frac{\alpha}{2}}\epsilon\|_{L^2}^2,\quad \langle \Lambda \epsilon,\epsilon\rangle=0$$
and
\begin{align*}
&\langle\Lambda\epsilon,|P+\epsilon|^{2\alpha}(P+\epsilon)-|P|^{2\alpha}P\rangle\\
=&\langle \Lambda\epsilon,(\alpha+1)|P|^{2\alpha}\epsilon+\alpha \bar P^{\alpha-1}P^{\alpha+1}\bar\epsilon\rangle+O(s^{-3})\\
=&\sum_{k=1}^2\langle \Lambda\epsilon,Q^{2\alpha}(y-z_k)\left((\alpha+1)\epsilon+\alpha \bar\epsilon\right)\rangle+O(s^{-3})\\
=&-\alpha \sum_{k=1}^2\int_\R yQ^{2\alpha-1}(y-z_k)Q^\prime(y-z_k)((2\alpha+1)\epsilon_1^2+\epsilon_2^2)\,dy+O(s^{-3}),
\end{align*}
it follows that
\begin{align*}
&\left(\frac{\lambda_s}{\lambda}\right)\langle \Lambda\epsilon,D^\alpha \epsilon+ \epsilon-(|P+\epsilon|^{2\alpha}(P+\epsilon)-|P|^{2\alpha}P)\rangle\\
=&\frac{\alpha}{2}\left(\frac{\lambda_s}{\lambda}\right)\|D^{\frac{\alpha}{2}}\epsilon\|_{L^2}^2+\alpha \left(\frac{\lambda_s}{\lambda}\right)\sum_{k=1}^2\int_\R yQ^{2\alpha-1}(y-z_k)Q^\prime(y-z_k)((2\alpha+1)\epsilon_1^2+\epsilon_2^2)\,dy\\
+&O(s^{-4}).
\end{align*}
The contribution involving $\mathcal E_P$ is controlled using \eqref{eq3.5}, \eqref{eq3.7} and the orthogonality conditions \eqref{eq3.2}. More precisely, we have
\begin{align*}
&\langle i\E_P,D^\alpha \epsilon+ \epsilon-(\alpha+1)|P|^{2\alpha}\epsilon-\alpha \bar P^{\alpha-1}P^{\alpha+1}\bar\epsilon\rangle\\
=&2\vec{m}^1_a\cdot \langle i\vec{E}(y-z),D^\alpha \epsilon+\epsilon-(2\alpha+1)Q^{2\alpha}(y-z)\epsilon_1-Q^{2\alpha}\epsilon_2\rangle+O(s^{-(3+\delta^*)})\\
=&2\vec{m}^1_a\cdot\langle i\vec{E},L_+\eta_1+iL_-\eta_2\rangle+O(s^{-(3+\delta^*)})=O(s^{-(3+\delta^*)}).
\end{align*}
Consequently,
\begin{equation}\label{eq3.30}
\begin{aligned}
B_1=&\alpha \left(\frac{\lambda_s}{\lambda}\right)\sum_{k=1}^2\int_\R yQ^{2\alpha-1}(y-z_k)Q^\prime(y-z_k)((2\alpha+1)\epsilon_1^2+\epsilon_2^2)\,dy\\
+&\frac{\alpha}{2}\left(\frac{\lambda_s}{\lambda}\right)\|D^{\frac{\alpha}{2}}\epsilon\|_{L^2}^2+O(s^{-(3+\delta^*)})
\end{aligned}
\end{equation}
Next we turn to $B_2$. Since $P_s=-\sum_{k}(z_k)_s\nabla P_k+O(s^{-2})$, we have
\begin{equation}\label{eq3.31}
\begin{aligned}
B_2=&\langle P_s,|P+\epsilon|^{2\alpha}(P+\epsilon)-|P|^{2\alpha}P-(\alpha+1)|P|^{2\alpha}\epsilon-\alpha\bar P^{\alpha-1}P^{\alpha+1}\bar\epsilon\rangle\\
=&-\langle \sum_{k=1}^2(z_k)_s\nabla P_k,\frac{\alpha(\alpha+1)}{2}P^{\alpha-1}\bar P^{\alpha}\epsilon^2+\frac{\alpha(\alpha-1)}{2}P^{\alpha+1}\bar P^{\alpha-2}\bar \epsilon^2\\
+&\alpha(\alpha+1) P^\alpha\bar P^{\alpha-1}|\epsilon|^2\rangle+O(s^{-(3+\frac{\alpha-1}{\alpha+1})})\\
=&-\alpha\sum_{k=1}^2\left[(z_k)_s\int_\R Q^{2\alpha-1}(y-z_k)Q^\prime(y-z_k)((2\alpha+1)\epsilon_1^2+\epsilon_2^2)\,dy\right]\\
+&O(s^{-(3+\frac{\alpha-1}{\alpha+1})}).
\end{aligned}
\end{equation}
Combining \eqref{eq3.30} and \eqref{eq3.31} and using the modulation estimate $|(z_k)_s+\frac{\lambda_s}{\lambda}z_k-\beta_k|\leq s^{-2}$ together with \eqref{eq3.10}, we arrive at
\begin{equation}\label{eq3.32}
\begin{aligned}
\frac{dH}{ds}=&\alpha \left(\frac{\lambda_s}{\lambda}\right)\sum_{k=1}^2\int_\R (y-z_k)Q^{2\alpha-1}(y-z_k)Q^\prime(y-z_k)((2\alpha+1)\epsilon_1^2+\epsilon_2^2)\,dy\\
+&\frac{\alpha}{2}\left(\frac{\lambda_s}{\lambda}\right)\|D^{\frac{\alpha}{2}}\epsilon\|_{L^2}^2+O(s^{-(3+\frac{11}{4}\delta)}).
\end{aligned}
\end{equation}

Step 3: $\frac{dJ_k}{ds}$. Differentiating $J_k$ directly, we obtain
\begin{equation*}
    \begin{aligned}
        \frac{dJ_k}{ds}=&(bz^{\frac{1}{2}})_s\Im\left(\int_\R \phi(y-z_k)\nabla\epsilon\bar\epsilon\,dy\right)+bz^{\frac{1}{2}}\Im\left(\int_\R (\phi(y-z_k))_s\nabla\epsilon\bar\epsilon\,dy\right)\\
        +&bz^{\frac{1}{2}}\Im\left(\int_\R \phi(y-z_k)(\nabla\epsilon\bar\epsilon)_s\,dy\right).
    \end{aligned}
\end{equation*}
The first two terms are lower-order contributions. Indeed, by \eqref{eq3.5}, \eqref{eq3.7} and \eqref{eq3.25}, together with Lemma \ref{lem5.1}, we have
\begin{equation}\label{eq3.33}
\left|(bz^{\frac{1}{2}})_s\Im\left(\int_\R \phi(y-z_k)\nabla\epsilon\bar\epsilon\,dy\right)\right|\lesssim|(bz^{\frac{1}{2}})_s|\|\epsilon\|_{H^{\frac{1}{2}}}^2\lesssim s^{-(3+\frac{\alpha}{\alpha+1})}
\end{equation}
and
\begin{equation}\label{eq3.34}
\left|bz^{\frac{1}{2}}\Im\left(\int_\R (\phi(y-z_k))_s\nabla\epsilon\bar\epsilon\,dy\right)\right|\lesssim|bz_s|\|\epsilon\|_{H^{\frac{1}{2}}}^2\lesssim s^{-(3+\frac{\alpha-1}{\alpha+1})}.
\end{equation}
For the remaining term, an integration by parts gives
\begin{equation}\label{eq3.35}
\Im\left(\int_\R \phi(y-z_k)(\nabla\epsilon\bar\epsilon)_s\,dy\right)=2\langle i\epsilon_s,\nabla\epsilon\phi^\prime(y-z_k)\rangle+\langle i\epsilon_s,\epsilon\phi^{\prime\prime}(y-z_k)\rangle.
\end{equation}
Recall that $\epsilon$ satisfies the equation
$$i\epsilon_s=D^\alpha \epsilon+\epsilon-[|P+\epsilon|^{2\alpha}(P+\epsilon)-|P|^{2\alpha}P]+i(\frac{\lambda_s}{\lambda})\Lambda\epsilon+(\gamma_s-1)\epsilon-\E_P.$$
Using \eqref{eq3.5}, \eqref{eq3.7} and \eqref{eq3.25}, together with Lemma \ref{lem5.2}, we obtain
\begin{equation}\label{eq3.36}
\begin{aligned}
\langle D^\alpha \epsilon,\nabla\epsilon\phi^\prime(y-z_k)\rangle=&\frac{\alpha-1}{2}\langle D^\alpha\epsilon,\epsilon,\phi^{\prime\prime}(y-z_k)\rangle+O(z^{-1}\|\epsilon\|_{H^{\frac{\alpha}{2}}}^2)\\
=&\frac{\alpha-1}{2}\langle D^\alpha\epsilon,\epsilon,\phi^{\prime\prime}(y-z_k)\rangle+O(s^{-(2+\frac{2}{\alpha+1})}).
\end{aligned}
\end{equation}
Note
$$\langle D^\alpha\epsilon,\epsilon,\phi^{\prime\prime}(y-z_k)\rangle=\int_\R\phi^{\prime\prime}(y-z_k)|D^{\frac{\alpha}{2}}\epsilon|^2\,dy+\langle [D^{\frac{\alpha}{2}},\phi^{\prime\prime}(y-z_k)]\epsilon,D^{\frac{\alpha}{2}}\epsilon\rangle,$$
and by commutator estimate $\|[D^{\frac{\alpha}{2}},g]f\|_{L^2}\lesssim\|f\|_{L^4}\|D^{\frac{\alpha}{2}}g\|_{L^4}$, we have
$$\| [D^{\frac{\alpha}{2}},\phi^{\prime\prime}(y-z_k)]\epsilon\|_{L^2}\lesssim\|\epsilon\|_{L^4}\|D^{\frac{\alpha}{2}}\phi^{\prime\prime}(y-z_k)\|_{L^4}\lesssim s^{-(1+\frac{\alpha+2}{2\alpha+2})}.$$
Thus
\begin{equation}\label{eq3.37}
\langle D^\alpha\epsilon,\epsilon,\phi^{\prime\prime}(y-z_k)\rangle=\int_\R\phi^{\prime\prime}(y-z_k)|D^{\frac{\alpha}{2}}\epsilon|^2\,dy+O(s^{-(2+\frac{\alpha+2}{2\alpha+2})}).
\end{equation}
Combining \eqref{eq3.36} and \eqref{eq3.37}, we conclude that
\begin{equation}\label{eq3.38}
\langle D^\alpha \epsilon,\nabla\epsilon\phi^\prime(y-z_k)\rangle=\frac{\alpha-1}{2}\int_\R\phi^{\prime\prime}(y-z_k)|D^{\frac{\alpha}{2}}\epsilon|^2\,dy+O(s^{-(2+\frac{\alpha+2}{2\alpha+2})}).
\end{equation}
The nonlinear remainder is estimated using Lemma \ref{lem5.1} and the fractional Leibniz rule $\|D^{\frac{1}{2}}(\epsilon)^2\|_L^2\lesssim\|\epsilon\|_{L^\infty}\|\epsilon\|_{\dot H^{\frac{1}{2}}}\lesssim\|\epsilon\|^2_{H^{\frac{\alpha}{2}}}$. This gives
\begin{equation*}
    \begin{aligned}
        &\left\langle |P+\epsilon|^{2\alpha}(P+\epsilon)-|P|^{2\alpha}P-(\alpha+1)|P|^{2\alpha}\epsilon-\alpha\bar P^{\alpha-1}P^{\alpha+1}\bar\epsilon,\nabla\epsilon\phi^\prime(y-z_k)\rangle\right|\\
        \lesssim&\|\phi^\prime\|_{W^{1,\infty}}\|\epsilon\|^3_{H^{\frac{\alpha}{2}}}\lesssim s^{-3}.
    \end{aligned}
\end{equation*}
Since $\phi^\prime(y-z_k)=0$ in $|y-z_k|\geq z$, the decay of $P_k$ and $Q$ yields
\begin{align*}
   & \||P|^{2\alpha}\phi^\prime(y-z_k)-Q^{2\alpha}(y-z_k)\phi^\prime(y-z_k)\|_{W^{1,\infty}}\\
   +&\|\bar P^{\alpha-1}P^{\alpha+1}\phi^\prime(y-z_k)-Q^{2\alpha}(y-z_k)\phi^\prime(y-z_k)\|_{W^{1,\infty}}\lesssim s^{-1}
\end{align*}
and
$$|Q^{2\alpha-1}(y-z_k)Q^\prime(y-z_k)\phi^\prime(y-z_k)-z^{-\frac{1}{2}}Q^{2\alpha}(y-z_k)Q^\prime(y-z_k)(y-z_k)|\lesssim z^{-\alpha(\alpha+1)}\lesssim s^{-2}.$$
It follows that
\begin{align*}
&\langle(\alpha+1)|P|^{2\alpha}\epsilon+\alpha\bar P^{\alpha-1}P^{\alpha+1}\bar\epsilon,\nabla\epsilon\phi^\prime(y-z_k)\rangle\\
=& \Re\left[\int_\R Q^{2\alpha}(y-z_k)\phi^\prime(y-z_k)((\alpha+1)\epsilon\nabla\bar\epsilon+\alpha\epsilon\nabla\epsilon)\,dy\right]+O(s^{-3})\\
=&-(\alpha z^{-\frac{1}{2}}) \left[\int_\R (y-z_k)Q^{2\alpha-1}(y-z_k)Q^\prime(y-z_k)((2\alpha+1)\epsilon_1^2+\epsilon_2^2)\,dy\right]\\
&-\frac{1}{2}\left[\int_\R Q^{2\alpha}(y-z_k)\phi^{\prime\prime}(y-z_k)((2\alpha+1)\epsilon_1^2+\epsilon_2^2)\,dy\right]+O(s^{-3}).
\end{align*}
Moreover, by integration by parts, we also have
$$\langle \epsilon,\nabla\epsilon\phi^\prime(y-z_k)\rangle=-\frac{1}{2}\int_\R |\epsilon|^2\phi^{\prime\prime}(y-z_k)\,dy=O(s^{-2}),$$
$$\langle i\Lambda\epsilon,\nabla\epsilon\phi^\prime(y-z_k)\rangle=\frac{1}{2}\Im \left(\int_\R \phi^\prime(y-z_k)\bar\epsilon\nabla\epsilon\,dy\right)=O(s^{-2}),$$
and
$$\langle\E_P,\nabla\epsilon\phi^\prime(y-z_k)\rangle=O(s^{-3}).$$
Combining the preceding estimates, we arrive at
\begin{equation}\label{eq3.39}
\begin{aligned}
2\langle i\epsilon_s,\nabla\epsilon\phi^\prime(y-z_k)\rangle=&(\alpha-1)\int_\R\phi^{\prime\prime}(y-z_k)|D^{\frac{\alpha}{2}}\epsilon|^2\,dy-\int_\R |\epsilon|^2\phi^{\prime\prime}(y-z_k)\,dy\\
+&(2\alpha z^{-\frac{1}{2}})\left[\int_\R (y-z_k)Q^{2\alpha-1}(y-z_k)Q^\prime(y-z_k)((2\alpha+1)\epsilon_1^2+\epsilon_2^2)\,dy\right]\\
+&\left[\int_\R Q^{2\alpha}(y-z_k)\phi^{\prime\prime}(y-z_k)((2\alpha+1)\epsilon_1^2+\epsilon_2^2)\,dy\right]+O(s^{-(2+\frac{\alpha+2}{2\alpha+2})})
\end{aligned}
\end{equation}
It remains to estimate the second term $\langle i\epsilon_s,\epsilon\phi^{\prime\prime}(y-z_k)\rangle$ in \eqref{eq3.35}. Using \eqref{eq3.5}, \eqref{eq3.7} and \eqref{eq3.25} and integrating by parts, we obtain
\begin{align*}
    &\langle |P+\epsilon|^{2\alpha}(P+\epsilon)-|P|^{2\alpha}P,\epsilon\phi^{\prime\prime}(y-z_k)\rangle\\
    =&\int_\R Q^{2\alpha}(y-z_k)\phi^{\prime\prime}(y-z_k)((2\alpha+1)\epsilon_1^2+\epsilon_2^2)\,dy+O(s^{-3}),
\end{align*}
$$\langle i\Lambda\epsilon,\epsilon\phi^{\prime\prime}(y-z_k)\rangle=-\Im \left(\int_\R y\nabla\epsilon\bar\epsilon\phi^{\prime\prime}(y-z_e]k)\,dy\right)=O(z^{\frac{1}{2}}\|\epsilon\|_{H^{\frac{1}{2}}}^2)=O(s^{-(1+\frac{\alpha}{\alpha+1})}).$$
Combining these estimates with \eqref{eq3.37}, we find
\begin{equation}\label{eq3.40}
\begin{aligned}
\langle i\epsilon_s,\epsilon\phi^{\prime\prime}(y-z_k)\rangle=&\int_\R\phi^{\prime\prime}(y-z_k)|D^{\frac{\alpha}{2}}\epsilon|^2\,dy+\int_\R |\epsilon|^2\phi^{\prime\prime}(y-z_k)\,dy\\
-&\left[\int_\R Q^{2\alpha}(y-z_k)\phi^{\prime\prime}(y-z_k)((2\alpha+1)\epsilon_1^2+\epsilon_2^2)\,dy\right]+O(s^{-(2+\frac{\alpha}{\alpha+1})}).
\end{aligned}
\end{equation}
Finally, combining \eqref{eq3.33}-\eqref{eq3.35}, \eqref{eq3.39} and \eqref{eq3.40}, we obtain
\begin{equation}\label{eq3.41}
\begin{aligned}
\frac{dJ_k}{ds}=&(\alpha bz^{\frac{1}{2}})\int_\R\phi^{\prime\prime}(y-z_k)|D^{\frac{\alpha}{2}}\epsilon|^2\,dy\\
&+(2\alpha b)\left[\int_\R (y-z_k)Q^{2\alpha-1}(y-z_k)Q^\prime(y-z_k)((2\alpha+1)\epsilon_1^2+\epsilon_2^2)\,dy\right]\\
+&O(s^{-(3+\frac{\alpha-1}{\alpha+1})}).
\end{aligned}
\end{equation}

Step 4: $\frac{dF}{ds}$. Combining the estimates established in the previous three steps, we obtain
\begin{equation*}
\begin{aligned}
\frac{dF}{ds}=&\frac{1}{\lambda^\alpha}\left[\frac{dH}{ds}+\frac{1}{2}(\frac{dJ_1}{ds}+\frac{dJ_2}{ds})-\alpha\left(\frac{\lambda_s}{\lambda}\right)\lambda^\alpha F\right]\\
=&\frac{1}{\lambda^\alpha}\Big[-\frac{\alpha}{2} \left(\frac{\lambda_s}{\lambda}\right)\int|\epsilon|^2\,dy+\frac{\alpha }{2}b\int_\R |D^{\frac{\alpha}{2}}\epsilon|^2(\phi^{\prime\prime}(y-z)+\phi^{\prime\prime}(y+z))z^{\frac{1}{2}}\,dy \\
+&\frac{\alpha}{2}\left(\frac{\lambda_s}{\lambda}\right)\int_\R \left(Q^{2\alpha}(y-z)+Q^{2\alpha}(y+z)\right)((2\alpha+1)\epsilon_1^2+\epsilon_2^2)\,dy+O(s^{-(3+\frac{11}{4}\delta)})\Big].
\end{aligned}
\end{equation*}
Since $b\sim -\frac{\lambda_s}{\lambda}\sim s^{-1}$, \eqref{eq3.25} and Lemma \ref{lem3.3} imply
\begin{equation*}
\frac{dF}{ds}\geq \frac{1}{\lambda^\alpha(s)}\left[O(s^{-(3+\frac{11}{4}\delta)})\right],
\end{equation*}
which gives the desired monotonicity estimate.
\end{proof}

\subsubsection{Estimates for $\|\epsilon\|_{H^{\frac{\alpha}{2}}}$}
We now conclude the proof of \eqref{eq3.13}. By Lemma \ref{lem3.4}, we have
\begin{equation*}
 \frac{1}{\lambda^\alpha(s)}\left[\frac{\mu_0}{2}\|\epsilon\|_{H^{\frac{\alpha}{2}}}^2\right]\leq F(s)=F(s)-F(s^{in})=-\int_{s}^{s^{in}}\frac{dF}{ds}\lesssim \int_{s}^{s^{in}} \frac{\tau^{-(3+\frac{11}{4}\delta)}}{\lambda^\alpha(\tau)}\,d\tau.
\end{equation*}
Using the bootstrap estimates for $\lambda$, we have $\lambda\sim s^{-2/(\alpha+1)}$, and hence the above inequality yields \eqref{eq3.13}.

\subsection{End of the proof of Lemma \ref{lem3.2}}
We conclude the proof of Lemma \ref{lem3.2} by adjusting the initial position $z(s^{in})$ through a topological argument. Define
$$f(s)=\sqrt{\frac{2}{C_a}}\frac{1}{\alpha}z^{\frac{\alpha+1}{2}},\quad \xi(s)=(f(s)-s)s^{-(1-\frac{15}{16}\delta)}.$$
By (\ref{eq3.17}) and $|z_s-bz|\lesssim s^{-1}$, we have
$$|f^\prime(s)-1|\lesssim s^{-\delta}.$$
For $\theta\in[-1,1]$, let $s^*(\theta)$ denote the corresponding bootstrap time $s^*$ defined in \eqref{eq3.6}, where the initial position $z(s^{in})$ is chosen so that $\xi(s^{in})=\theta$. Suppose, for contradiction, that $s^*(\theta)\in(s_0,s^{in}]$ for every $\theta\in[-1,1]$. Since all the bootstrap estimates in \eqref{eq3.5}, except for the one involving $z(s)$, have been strictly improved, the definition of $s^*(\theta)$ implies that  $\xi(s^*(\theta))$ must attain one of the boundary values 1 or -1.

Moreover, if $\xi(s)=1$, then
$$\xi^\prime(s)=s^{-(1-\frac{15}{16}\delta)}(f^\prime(s)-1)-(1-\frac{15}{16}\delta)s^{-1}=O(s^{-(1+\frac{1}{16}\delta)})-(1-\frac{15}{16}\delta)s^{-1}<0.$$
Similarly, if $\xi(s)=-1$, then $\xi^\prime(s)>0$. This yields that $s^*(1)=s^{in}$ and $s^*(-1)=s^{in}$. Finally we define $\Phi:[-1,1]\to\{1,-1\}$, $\Phi(\theta)=\xi(s^*(\theta))$. Then $\Phi$ is a continuous function but $\Phi(-1)=-1$, $\Phi(1)=1$, which is a contradiction.

\section{Compactness arguments}
In this section, we complete the proof of the main theorem by means of a compactness argument. Such a procedure is standard in the construction of blow-up solutions and has been used in related works, see, for example, \cite{martel2005asymptotic,raphael2011existence,merle1990construction,combet2010multi}. We first construct a sequence of backward solutions with uniform estimates, and then extract a convergent subsequence to obtain the desired solution.
\subsection{Construction of a sequence of backwards solutions}
\begin{lem}\label{lem4.1}
There exists $-1\ll t_0<0$ depending only on $\alpha$ and a sequence of solutions $u_n(t)\in C^0([t_0,t^{in}],H^{\frac{\alpha}{2}})$ of (\ref{eq1.1}) with
\begin{equation}\label{eq4.1}
u_n(t,x)=\frac{e^{i\gamma_n(t)}}{\lambda^{\frac{1}{2}}_n(t)}\left[P(\frac{x}{\lambda_n(t)},\vec{p}_n(t))+\epsilon_n(t,\frac{x}{\lambda_n(t)})\right],
\end{equation} 
where $\vec{p}_n(t)=(\lambda_n(t),z_n(t),b_n(t),\beta_n(t),\gamma_n(t))$. Moreover, the following estimates hold for all $t\in[t_0,t^{in}]$:

\begin{equation}\label{eq4.2}
\begin{aligned}
&\left|\lambda_n-\left(\frac{\alpha-1}{\alpha+1}\right)^{\frac{2}{\alpha-1}}|t|^{\frac{2}{\alpha-1}}\right|\lesssim|t|^{\frac{2}{\alpha-1}+\delta},\quad|b_n|+|\beta_n|+|\tilde\gamma_n|+\|\epsilon_n\|_{H^{\frac{\alpha}{2}}}\lesssim|t|^{\frac{\alpha+1}{\alpha-1}},\\
&\left|z_n-\left(\frac{(\alpha+1)^2C_a}{2}\right)^{\frac{1}{\alpha+1}}\left(\frac{\alpha+1}{\alpha-1}\right)^{\frac{2}{\alpha-1}}|t|^{-\frac{2}{\alpha-1}}\right|\lesssim |t|^{-\frac{2}{\alpha-1}+\delta},
\end{aligned}
\end{equation}
where $\tilde\gamma_n(t)=\gamma_n(t)-\left(\frac{\alpha+1}{\alpha-1}\right)^{\frac{\alpha+1}{\alpha-1}}|t|^{-\frac{\alpha+1}{\alpha-1}}$.
\end{lem}

\begin{proof}
For each sufficiently large $n$, we apply Lemma \ref{lem3.1} with $s^{in}=n$ and $t^{in}=-\frac{\alpha+1}{\alpha-1}(s^{in})^{-\frac{\alpha-1}{\alpha+1}}$. This yields a sequence of solutions $u_n$ satisfying \eqref{eq3.3}, \eqref{eq3.4} and \eqref{eq3.5}. The estimate for $\lambda_n$ in \eqref{eq3.4} allows us to compare the original time variable $t$ with the rescaled time $s$. More precisely, since $|\lambda_n(s)-s^{-\frac{2}{\alpha+1}}|\lesssim s^{-(\frac{2}{\alpha+1}+\frac{7}{8}\delta)}$, we have
\begin{equation}\label{eq4.3}
t(s)=t^{in}-\int_s^{s^{in}}\lambda_n^\alpha(\tau)\, d\tau=-\frac{\alpha+1}{\alpha-1}s^{-\frac{\alpha-1}{\alpha+1}}+O(s^{-(\frac{\alpha-1}{\alpha+1}+\frac{7}{8}\delta)}).
\end{equation}
Thus we can choose a $t_0$ depending only on $s_0$ (and hence only on $\alpha$), such that $[t_0,t^{in}]$ is contained in the lifespan of all $u_n$. Estimates \eqref{eq4.2} then follows from \eqref{eq3.4}, \eqref{eq3.5} and \eqref{eq4.3}.
\end{proof}

\subsection{Proof of the main theorem}
We first record a weak stability property of \eqref{eq1.1} and the corresponding convergence of the modulation parameters. Its proof is similar to that of Lemma 5.5 in \cite{lan2026construction} and is therefore omitted.
\begin{lem}\label{lem4.2}
Let $u_n\in C(I,H^{\alpha/2}(\mathbb R))$ be a sequence of solutions to \eqref{eq1.1}, where $I=[t_0,T]$ is a compact interval.
Assume that
$$ u_n(t_0)\rightharpoonup u_0\quad\text{in } H^{\alpha/2}(\mathbb R)\quad\text{as } n\to\infty,\qquad
\sup_n\sup_{t\in I}\|u_n(t)\|_{H^{\alpha/2}}<\infty.$$

Denote by $u$ the maximal solution to \eqref{eq1.1} with $u(t_0)=u_0$. Then the following hold.

\begin{enumerate}
\item[\textup{(i)}]
The solution $u$ exists on $I$ and satisfies
$$u_n(t)\rightharpoonup u(t)\quad\text{in } H^{\alpha/2}(\mathbb R)\quad\text{for all } t\in I.$$

\item[\textup{(ii)}]
Suppose in addition that each $u_n$ admits the decomposition \eqref{eq4.1}
on $I$ and each $\epsilon_n$ satisfies orthogonality conditions \eqref{eq3.2}. Assume
$$\sup_n\left\|\vec{p}_n(t)\right\|_{C^1(I)}<\infty.$$
Then, after passing to a subsequence, $u$ admits the decomposition \eqref{eq3.1}.
Moreover, as $n\to\infty$, the corresponding decomposition $(\vec{p},\epsilon)$ satisfies
$$\vec p_n(t)\longrightarrow\vec p(t)\quad\text{uniformly on } I,
    \quad
    \varepsilon_n(t)\rightharpoonup\varepsilon(t)
    \quad\text{in } H^{\alpha/2}(\mathbb R)
    \quad\text{for all } t\in I.
$$
\end{enumerate}
\end{lem}

We now apply Lemma \ref{lem4.2} to the sequence $u_n$
constructed in Lemma \ref{lem4.1}. By \eqref{eq4.1} and \eqref{eq4.2}, the sequence $u_n(t_0)$ is bounded in $H^{\alpha/2}(\mathbb R)$.
After passing to a subsequence, we have  $u_n(t_0)\rightharpoonup u_0 \quad\text{in } H^{\alpha/2}(\mathbb R) $
for some $u_0\in H^{\alpha/2}(\mathbb R)$.
Denote by $u$ the maximal solution to \eqref{eq1.1} with $u(t_0)=u_0$.

Fix $t_0<T<0$ and set $I=[t_0,T]$. Since $t_n^{\mathrm{in}}\to0$, we have $I\subset[t_0,t_n^{\mathrm{in}}]$ for all large enough n. On $I$, estimate \eqref{eq4.2} gives a uniform $H^{\alpha/2}$ bound for $u_n$ and a uniform bound for $|\vec{p}_n|$. Moreover, the modulation estimates yield a uniform bound for the time derivatives of $\vec{p_n}(t)$.

Applying Lemma \ref{lem4.2} on $I$ and taking a diagonal
subsequence as $T\to 0^-$, we obtain $u\in C([t_0,0),H^{\alpha/2}(\mathbb R))$ with decomposition
$$u(t,x)=\frac{e^{i\gamma(t)}}{\lambda(t)^{1/2}}\left[P\!\left(\frac{x}{\lambda(t)},\vec p(t)\right) +\varepsilon\!\left(t,\frac{x}{\lambda(t)}\right)\right].$$
Here $\vec p_n\to\vec p$ locally uniformly on $[t_0,0)$ and
$\varepsilon_n(t)\rightharpoonup\varepsilon(t)$ in $H^{\alpha/2}(\R)$
for all $t\in[t_0,0)$. In particular, the bounds in \eqref{eq4.2} for
$\lambda_n,z_n,b_n$ and $\beta_n$ pass to the limit and the corresponding bound for $\|\varepsilon(t)\|_{H^{\alpha/2}}$ follows by weak lower semicontinuity.

We next identify the asymptotic behavior of the parameters as $t\to0^-$. By \eqref{eq4.2}, we have
$$\left|\lambda(t)-\left(\frac{\alpha-1}{\alpha+1}\right)^{\frac{2}{\alpha-1}}|t|^{\frac{2}{\alpha-1}}\right|\lesssim|t|^{\frac{2}{\alpha-1}+\delta},$$
hence
$$\lambda(t)=|t|^{\frac{2}{\alpha-1}}(\lambda^*+o(1)),$$
where $\lambda^*=\left(\frac{\alpha-1}{\alpha+1}\right)^{\frac{2}{\alpha-1}}$. Similarly, estimates for $z$ and $\lambda$ in \eqref{eq4.2} give
$$x(t)\triangleq \lambda(t)z(t)=x^*+o(1),$$
where $x^*=\left(\frac{(\alpha+1)^2C_a}{2}\right)^{\frac{1}{\alpha+1}}$. Since the correction terms contained in $P$ are of lower order and the error term satisfies $\|\epsilon(t)\|_{H^{\frac{\alpha}{2}}}\to 0$ as $t\to 0^-$, the decomposition above yields
$$\left\|u(t)-\frac{e^{i\gamma(t)}}{\lambda^{\frac{1}{2}}(t)}\left[Q(\frac{x-x(t)}{\lambda(t)})+Q(\frac{x+x(t)}{\lambda(t)})\right]\right\|_{H^{\frac{\alpha}{2}}}\to 0 \text{ as } t\to 0^-.$$
It remains to determine the blow-up rate. By decay of $Q$, the interaction between the two solitary waves is negligible. Hence
$$\|Q(\frac{x-x(t)}{\lambda(t)})+Q(\frac{x+x(t)}{\lambda(t)})\|_{\dot{H}^\frac{\alpha}{2}}^2=\lambda^{-\alpha}(t)\left(2\|Q\|_{\dot{H}^{\frac{\alpha}{2}}}^2+o(1)\right).$$
Combining this with the asymptotic behavior of $\lambda(t)$, we obtain \eqref{eq1.6}.

\appendix
\section{Proof of Lemma \ref{lem5.2}}

\begin{proof}
We observe that
$$\langle D^\alpha f,f^\prime a\rangle=\langle f,D^\alpha(f^\prime a)\rangle=-\langle f,a^\prime D^\alpha f +a D^\alpha f^\prime\rangle,$$
thus
$$\langle D^\alpha f,f^\prime a\rangle=\frac{1}{2}\langle f,D^{\alpha}(f^\prime a)-aD^\alpha f^\prime-a^\prime D^\alpha f\rangle,$$
then
$$\langle D^\alpha,f^\prime a\rangle-\frac{\alpha-1}{2}\langle D^\alpha f,fa^\prime\rangle=\frac{1}{2}\langle f,[D^\alpha,a]f^\prime-\alpha a^\prime D^\alpha f\rangle.$$
Note 
\begin{align*}
    &\left([D^\alpha,a]f^\prime-\alpha a^\prime D^\alpha f\right)^\wedge(\xi)\\
    =&2\pi i\int_\R \left[|\xi|^\alpha(\xi-\eta)-|\xi-\eta|^\alpha(\xi-\eta)-\alpha\eta|\xi-\eta|^\alpha\right]\hat a(\eta)\hat f(\xi-\eta)\,d\eta,
\end{align*}
we obtain
\begin{equation}\label{eq5.1}
\begin{aligned}
&|\langle f,[D^\alpha,a]f^\prime-\alpha a^\prime D^\alpha f\rangle|\\
\sim&\left|\int_\R\int_\R \left[|\xi|^\alpha(\xi-\eta)-|\xi-\eta|^\alpha(\xi-\eta)-\alpha\eta|\xi-\eta|^\alpha\right]\hat a(\eta)\hat f(\xi-\eta)\hat f(\xi)\, d\eta d\xi\right|\\
=&\left|\int_\R\int_\R \left[|\theta+\eta|^\alpha\theta-|\theta|^\alpha\theta-\alpha\eta|\theta|^\alpha\right]\hat a(\eta)\hat f(\theta)\hat f(\theta+\eta)\, d\theta d\eta\right|
\end{aligned}
\end{equation}
Write $\tau(\theta,\eta)=|\theta+\eta|^\alpha\theta-|\theta|^\alpha\theta-\alpha\eta|\theta|^\alpha$, clearly we have 
$$|\tau(\theta,\eta)|\lesssim |\eta|^2|\theta|^{\alpha-1}+|\eta|^{\alpha+1}.$$
Thus 
\begin{align*}
|\langle f,[D^\alpha,a]f^\prime-\alpha a^\prime D^\alpha f\rangle|\lesssim& \int_\R\int_\R \left(|\eta|^2|\theta|^{\alpha-1}+|\eta|^{\alpha+1}\right)|\hat a(\eta)||\hat f(\theta)||\hat f(\theta+\eta)|\, d\theta d\eta\\
=&\int_\R |\eta|^2|\hat a(\eta)|\int_\R |\theta|^{\alpha-1}|\hat f(\theta)||\hat f(\theta+\eta)|\,d\theta d\eta\\
+&\int_\R |\eta|^{\alpha+1}|\hat a(\eta)|\int_\R |\hat f(\theta)||\hat f(\theta+\eta)|\,d\theta d\eta\\
\lesssim & \|\eta^2 \hat a(\eta)\|_{L^1}\|D^{\alpha-1}f\|_{L^2}\|f\|_{L^2}+\|\eta^{\alpha+1}\hat a(\eta)\|_{L^1}\|f\|_{L^2}^2
\end{align*}

\end{proof}

\bibliographystyle{amsplain}
\bibliography{ref}

@article{half-wave,
  title={Nondispersive solutions to the $L^2$-critical half-wave equation},
  author={Krieger, J. and Lenzmann, E. and Rapha{\"e}l, P.},
  journal={Arch. Ration. Mech. Anal.},
  volume={209},
  number={1},
  pages={61--129},
  year={2013},
  publisher={Springer}
}

@article{application1,
  title={On the continuum limit for discrete NLS with long-range lattice interactions},
  author={Kirkpatrick, K. and Lenzmann, E. and Staffilani, G.},
  journal={Comm. Math. Phys.},
  volume={317},
  number={3},
  pages={563--591},
  year={2013},
  publisher={Springer}
}

@article{application2,
  title={Dispersive wave turbulence in one dimension},
  author={Cai, D. and Majda, A. J. and McLaughlin, D. W. and Tabak, E. G.},
  journal={Phys. D},
  volume={152},
  pages={551--572},
  year={2001},
  publisher={Elsevier}
}

@article{application3,
  title={A one-dimensional model for dispersive wave turbulence},
  author={Majda, A. J. and McLaughlin, D. W. and Tabak, E. G.},
  journal={J. Nonlinear Sci.},
  volume={7},
  number={1},
  pages={9--44},
  year={1997},
  publisher={Springer}
}

@article{application4,
  title={Existence and dynamic stability of solitary wave solutions of equations arising in long wave propagation},
  author={Weinstein, M. I.},
  journal={Commun. Partial Differ. Equ.},
  volume={12},
  number={10},
  pages={1133--1173},
  year={1987},
  publisher={Taylor \& Francis}
}

@article{application5,
  title={Nonlinear fractional Schr{\"o}dinger equations in one dimension},
  author={Ionescu, A. D. and Pusateri, F.},
  journal={J. Funct. Anal.},
  volume={266},
  number={1},
  pages={139--176},
  year={2014},
  publisher={Elsevier}
}

@article{application6,
  title={Global well-posedness for the fractional nonlinear Schr{\"o}dinger equation},
  author={Guo, B. and Huo, Z.},
  journal={Commun. Partial Differ. Equ.},
  volume={36},
  number={2},
  pages={247--255},
  year={2010},
  publisher={Taylor \& Francis}
}

@article{application7,
  title={On the Cauchy problem of fractional Schr{\"o}dinger equation with Hartree type nonlinearity},
  author={Cho, Y. and Hajaiej, H. and Hwang, G. and Ozawa, T.},
  journal={Funkcial. Ekvac.},
  volume={56},
  number={2},
  pages={193--224},
  year={2013},
  publisher={Division of Functional Equations, The Mathematical Society of Japan}
}

@article{application8,
  title={Profile decompositions and blowup phenomena of mass critical fractional Schr{\"o}dinger equations},
  author={Cho, Y. and Hwang, G. and Kwon, S. and Lee, S.},
  journal={Nonlinear Anal.},
  volume={86},
  pages={12--29},
  year={2013},
  publisher={Elsevier}
}

@article{application9,
  title={Numerical study of fractional nonlinear Schr{\"o}dinger equations},
  author={Klein, C. and Sparber, C. and Markowich, P.},
  journal={Philos. Trans. Roy. Soc. A},
  volume={470},
  number={2172},
  pages={20140364},
  year={2014}
}

@article{Q1,
  title={Uniqueness of non-linear ground states for fractional Laplacians in $\mathbb{R}$},
  author={Frank, R. L. and Lenzmann, E},
  volume = {210},
  journal = {Acta Math.},
  number = {2},
  pages = {261 -- 318},
  year = {2013},
}

@article{merle1990construction,
  title={Construction of solutions with exactly k blow-up points for the Schr{\"o}dinger equation with critical nonlinearity},
  author={Merle, F.},
  journal={Comm. Math. Phys.},
  volume={129},
  number={2},
  pages={223--240},
  year={1990},
  publisher={Springer}
}

@article{martel2005asymptotic,
  title={Asymptotic N-soliton-like solutions of the subcritical and critical generalized Korteweg-de Vries equations},
  author={Martel, Y.},
  journal={Amer. J. Math.},
  volume={127},
  number={5},
  pages={1103--1140},
  year={2005},
  publisher={Johns Hopkins University Press}
}

@article{raphael2011existence,
  title={Existence and uniqueness of minimal blow-up solutions to an inhomogeneous mass critical NLS},
  author={Rapha{\"e}l, P. and Szeftel, J.},
  journal={J. Amer. Math. Soc.},
  volume={24},
  number={2},
  pages={471--546},
  year={2011}
}

@article{combet2010multi,
  title={Multi-soliton solutions for the supercritical gKdV equations},
  author={Combet, V.},
  journal={Commun. Partial Differ. Equ.},
  volume={36},
  number={3},
  pages={380--419},
  year={2010},
  publisher={Taylor \& Francis}
}

@article{eychenne2023decay,
  title={Decay of solitary waves of fractional Korteweg-de Vries type equations},
  author={Eychenne, A. and Valet, F.},
  journal={J. Differ. Equ.},
  volume={363},
  pages={243--274},
  year={2023},
  publisher={Elsevier}
}

@article{merle2004universality,
  title={On universality of blow-up profile for L 2 critical nonlinear Schr{\"o}dinger equation},
  author={Merle, F. and Raphael, P.},
  journal={Invent. Math.},
  volume={156},
  number={3},
  pages={565--672},
  year={2004},
  publisher={Springer}
}

@article{frohlich2007boson,
  title={Boson stars as solitary waves},
  author={Fr{\"o}hlich, J. and Jonsson, B. G. and Lenzmann, E.},
  journal={Comm. Math. Phys.},
  volume={274},
  number={1},
  pages={1--30},
  year={2007},
  publisher={Springer}
}

@article{martel2018strongly,
  author = {Martel, Y. and Raphael, P.},
  title = {Strongly interacting blow up bubbles for the mass
           critical nonlinear {Schr{\"o}dinger} equation},
  journal = {Ann. Sci. Éc. Norm. Supér.},
  volume = {51},
  number = {3},
  pages = {701--737},
  year = {2018},
  doi = {10.24033/asens.2364}
}

@article{VanDuongDinh,
title = {On blow-up solutions to the focusing mass-critical nonlinear fractional Schrödinger equation},
journal = {Commun. Pure Appl. Anal.},
volume = {18},
number = {2},
pages = {689-708},
year = {2019},
issn = {1534-0392},
author = {Van D. D.}
}

@article{combet2018construction,
  title={Construction of multibubble solutions for the critical GKDV equation},
  author={Combet, V. and Martel, Y.},
  journal={SIAM J. Math. Anal.},
  volume={50},
  number={4},
  pages={3715--3790},
  year={2018},
  publisher={SIAM}
}

@article{dinh2018blow,
  title={Blow-up criteria for fractional nonlinear Schr$\backslash$" odinger equation},
  author={Dinh, V.},
  journal={arXiv preprint arXiv:1808.07368},
  year={2018}
}

@article{pilod2024dynamics,
  title={Dynamics of the collision of two nearly equal solitary waves for the {Zakharov--Kuznetsov} equation},
  author={Pilod, D. and Valet, F.},
  journal={Comm. Math. Phys.},
  volume={405},
  number={12},
  pages={287},
  year={2024},
  publisher={Springer}
}

@article{lan2026construction,
  title={Construction of blow-up solution with minimal mass for 2D cubic Zakharov--Kuznetsov equation},
  author={Lan, Y. and Yuan, X.},
  journal={Journal of Functional Analysis},
  pages={111709},
  year={2026},
  publisher={Elsevier}
}

@article{weinstein1983sharp,
  author = {Weinstein, M. I.},
  title = {Nonlinear {Schr{\"o}dinger} equations and sharp interpolation estimates},
  journal = {Comm. Math. Phys.},
  volume = {87},
  pages = {567--576},
  year = {1983}
}

@article{dodson2015global,
  title={Global well-posedness and scattering for the mass critical nonlinear Schr{\"o}dinger equation with mass below the mass of the ground state},
  author={Dodson, B.},
  journal={Adv. Math.},
  volume={285},
  pages={1589--1618},
  year={2015},
  publisher={Elsevier}
}

@article{merle1993,
  author = {Merle, F.},
  title = {Determination of blow-up solutions with minimal mass for nonlinear {Schr{\"o}dinger} equations with critical power},
  journal = {Duke Math. J.},
  volume = {69},
  pages = {427--454},
  year = {1993}
}

@article{dodson2024,
  author = {Dodson, B.},
  title = {A determination of the blowup solutions to the focusing, quintic {NLS} with mass equal to the mass of the soliton},
  journal = {Anal. PDE},
  volume = {17},
  pages = {1693--1760},
  year = {2024}
}

@article{ogawa1991,
  author = {Ogawa, T. and Tsutsumi, Y.},
  title = {Blow-up of $H^1$ solutions for the one-dimensional nonlinear {Schr{\"o}dinger} equation with critical power nonlinearity},
  journal = {Proc. Amer. Math. Soc.},
  volume = {111},
  pages = {487--496},
  year = {1991}
}

@article{perelman2001,
  author = {Perelman, G.},
  title = {On the formation of singularities in solutions of the critical nonlinear {Schr{\"o}dinger} equation},
  journal = {Ann. Henri Poincar{\'e}},
  volume = {2},
  pages = {605--673},
  year = {2001}
}

@article{mr2005,
  author = {Merle, F. and Raphael, P.},
  title = {The blow-up dynamic and upper bound on the blow-up rate for critical nonlinear {Schr{\"o}dinger} equation},
  journal = {Ann. of Math.},
  volume = {161},
  pages = {157--222},
  year = {2005}
}

@article{raphael2005,
  author = {Raphael, P.},
  title = {Stability of the log-log bound for blow up solutions to the critical non linear {Schr{\"o}dinger} equation},
  journal = {Math. Ann.},
  volume = {331},
  pages = {577--609},
  year = {2005}
}

@article{mr2006,
  author = {Merle, F. and Raphael, P.},
  title = {On a sharp lower bound on the blow-up rate for the $L^2$ critical nonlinear {Schr{\"o}dinger} equation},
  journal = {J. Amer. Math. Soc.},
  volume = {19},
  pages = {37--90},
  year = {2006}
}

@article{fan2017,
  author = {Fan, C.},
  title = {Log-log blow up solutions blow up at exactly $m$ points},
  journal = {Ann. Inst. H. Poincar{\'e} C Anal. Non Lin{\'e}aire},
  volume = {34},
  pages = {1429--1482},
  year = {2017}
}

@article{csz2024,
  author = {Cao, D. and Su, Y. and Zhang, D.},
  title = {Construction of multi-bubble blow-up solutions to the $L^2$-critical half-wave equation},
  journal = {J. Lond. Math. Soc.},
  volume = {110},
  pages = {e12974},
  year = {2024}
}

@misc{kkp2025,
  author = {Kim, T. and Kwon, S. and Park, J.},
  title = {Blow-up construction and instability for mass-critical half-wave equation with slightly superthreshold mass},
  howpublished = {arXiv:2508.07787},
  year = {2025}
}

@misc{park2026,
  author = {Park, J.},
  title = {Finite-time blow-up for the mass-critical half-wave equation with negative energy},
  howpublished = {arXiv:2607.28194},
  year = {2026}
}

@misc{kkp2026,
  author = {Kim, T. and Kwon, S. and Park, J.},
  title = {A log-log upper bound on blow-up rates for the mass-critical half-wave equation},
  howpublished = {arXiv:2607.28192},
  year = {2026}
}

\end{document}